\PassOptionsToPackage{dvipsnames,table}{xcolor}
\documentclass[12pt,english]{article}

\usepackage[utf8]{inputenc}

\usepackage[a4paper]{geometry}
\usepackage{fancyhdr}
\usepackage{amsmath,amssymb}
\usepackage{tikz}

\makeatletter

\renewcommand*\env@cases[1][1.2]{%
  \let\@ifnextchar\new@ifnextchar
  \left\lbrace
  \def\arraystretch{#1}%
  \array{@{\,}c@{\ }l@{}}%
}
\makeatother

\numberwithin{equation}{section}
\newcommand{\LB}{\lambda_{\mathrm B}}

\usepackage{authblk}
\usepackage[dvipsnames]{xcolor}
\usepackage{latexsym,amssymb}
\usepackage{amsmath,amsthm,amsxtra,amsbsy,accents}
\usepackage{mathtools}
\usepackage{mathrsfs}
\usepackage{bm}
\usepackage{hyperref}

\usepackage{esint}

\DeclareMathAlphabet{\mathup}{OT1}{\familydefault}{m}{n}

\DeclarePairedDelimiter{\abs}{\lvert}{\rvert}
\DeclarePairedDelimiter{\norm}{\lVert}{\rVert}
\DeclarePairedDelimiter{\bra}{(}{)}
\DeclarePairedDelimiter{\pra}{[}{]}
\DeclarePairedDelimiter{\set}{\{}{\}}
\DeclarePairedDelimiter{\skp}{\langle}{\rangle}

\makeatletter
\newcommand{\customlabel}[2]{%
   \protected@write \@auxout {}{\string \newlabel {#1}{{#2}{\thepage}{#2}{#1}{}} }%
   \hypertarget{#1}{}
}
\makeatother

\numberwithin{figure}{section}

\def\calA{{\mathcal A}}  
\def\calD{{\mathcal D}} \def\calE{{\mathcal E}} \def\calF{{\mathcal F}}
  
\def\calJ{{\mathcal J}}  \def\calL{{\mathcal L}}
\def\calM{{\mathcal M}}  
\def\calP{{\mathcal P}}  \def\calR{{\mathcal R}}
\def\calS{{\mathcal S}}

\def\rmd{{\mathrm d}}

 \def\rmB{{\mathrm B}} \def\rmC{{\mathrm C}}
\def\rmD{{\mathrm D}}  
 \def\rmH{{\mathrm H}} 
  \def\rmL{{\mathrm L}}

 \def\rmT{{\mathrm T}} 
\def\rmV{{\mathrm V}}

  \def\scrL{{\mathscr  L}}

 \def\bbN{{\mathbb N}} 
  \def\bbR{{\mathbb R}}
 \def\bbT{{\mathbb T}} 
  
 \def\bbZ{{\mathbb Z}}

\newtheorem{theorem}{Theorem}[section]
\newtheorem{lemma}[theorem]{Lemma}
\newtheorem{corollary}[theorem]{Corollary}
\newtheorem{definition}[theorem]{Definition}

\newtheorem{proposition}[theorem]{Proposition}
\newtheorem{remark}[theorem]{Remark}

\makeatletter
\newcommand{\oset}[3][0ex]{%
  \mathrel{\mathop{#3}\limits^{
    \vbox to#1{\kern-2\ex@
    \hbox{$\scriptstyle#2$}\vss}}}}
\makeatother

\DeclareMathOperator*{\esssup}{ess\,sup}

\DeclareMathOperator{\shift}{\rmT}

\DeclareMathOperator{\babla}{\overline{\nabla}}

\DeclareMathOperator{\bdiv}{\overline{\div}}

\DeclareMathOperator{\divCDiff}{\div}

\definecolor{rot}{rgb}{1.000,0.000,0.000}

\newcommand{\N}{\mathbb{N}}
\newcommand{\R}{\mathbb{R}}

\newcommand{\cE}{\mathcal{E}}
\newcommand{\cR}{\mathcal{R}}

\newcommand{\cJ}{\mathcal{J}}
\newcommand{\cA}{\mathcal{A}}
\newcommand{\cS}{\mathcal{S}}
\newcommand{\cD}{\mathcal{D}}

\newcommand{\e}{\mathrm{e}}

\newcommand{\Eu}{\mathrm{E}}
\newcommand{\ti}{{\times}}
\renewcommand{\L}{\mathrm{L}}

\newcommand{\C}{\mathsf{C}}
\newcommand{\vertrule}{\raisebox{0.03em}{\rule{0.08em}{0.66em}}}
\newcommand{\CC}{\mathsf{C}\!\!\vertrule\;}

\newcommand{\AC}{\mathrm{AC}}

\newcommand{\dom}{\mathrm{dom}}

\newcommand{\D}{\mathrm{D}}
\newcommand{\dd}{\,\mathrm{d}}
\renewcommand{\div}{\mathop{\mathrm{div}}}

\definecolor{rot}{rgb}{1.000,0.000,0.000}

\newcommand{\one}{1\!\!1}

\newcommand{\CE}{\mathrm{CE}}
\newcommand{\lCE}{\overline{\mathrm{CE}}}

\usepackage{babel}

\usepackage{enumerate}

\newcommand{\XX}{{\mathbb{T}^d}}
\newcommand{\XN}{{\mathbb{Z}^d_N}}
\newcommand{\YY}{{\mathbb{T}^d;\mathbb{R}^d}}
\newcommand{\YYY}{{(\mathbb{T}^d;\mathbb{R}^d)}}
\newcommand{\YN}{{\mathbb{Z}^d_N\ti\Eu}}

\begin{document}

\title{From chemical reactions to the porous medium equation:\\ A discrete-to-continuum limit via\\ convergence of gradient systems}

\author[1]{Georg Heinze}
\author[2]{Alexander Mielke}
\author[3]{Artur Stephan}
\affil[1]{{
\small
Weierstrass Institute, Berlin, Germany. Email:
\texttt{georg.heinze@wias-berlin.de}
}}

\affil[2]{{
\small\begin{minipage}[t]{0.85\linewidth}
Weierstra\ss-Institut f\"ur Angewandte Analysis und Stochastik, 10117 Berlin, Germany;\vspace{-0.2em}\newline
Current address: Vienna Centre for Advanced Studies (ViCAS), 1010 Wien, Austria.\vspace{-0.2em}\newline
Email: \texttt{alexander.mielke@wias-berlin.de}
\end{minipage}
}}
\affil[3]{{
\small
Technische Universität Wien, Vienna, Austria. Email:
\texttt{artur.stephan@tuwien.ac.at}
}}

\date{December 4, 2026}

\maketitle


\lhead{Chem. React. and PME}
\rhead{G. Heinze, A. Mielke, A. Stephan}
\chead{December 4, 2026}

\begin{abstract}

We investigate the convergence of spatial discretizations for the porous medium equation (PME) on the $d$-dimensional torus.
Understanding the PME as a gradient flow of the Boltzmann entropy and a dissipation mechanism incorporating a nonlinear and nonconcave mobility, we interpret its
spatial discretization as a chemical reaction system.
We show convergence not only on the level of solutions, but
also on the level of the gradient systems governing the equations by
exploiting the theory of evolutionary $\Gamma$-convergence for gradient
systems in the sense of the energy-dissipation principle (EDP convergence). 
For this we derive the suitable liminf estimates and construct recovery sequences. 
The latter construction builds on recent works by Fehrman, Gess and Heydecker on large-deviation theory for interacting particle systems with nonlinear jump rates.

\end{abstract}

\section{Introduction}

In this work we are interested in a spatial discretization of the porous medium equation
\begin{align}
\label{eq:PME-Intro}  \tag{PME}
\partial_t\rho(t,x) = \frac 1 \alpha \Delta \rho^\alpha(t,x),\quad x\in\bbT^d, 
\quad t\in[0,T],\quad \rho(0,x)=\rho_0(x) , 
\end{align}
that corresponds to a reaction-rate equation in a discrete lattice. 
Here $\alpha\geq 1$ is a real parameter and $T>0$ a fixed time horizon. We consider the evolution 
equation on the $d$-dimensional torus $\bbT^d$ with the initial condition $\rho_0\in\L^1(\bbT^d)$. 

As one of the most important nonlinear parabolic equations, this equation has played a central role in the development of 
analytical methods for nonlinear partial differential equations. The analysis has started with explicit fundamental solutions 
in terms of Barenblatt profiles, which provide scaling behavior and dynamical features as long-time asymptotics. 
This led to the theory of nonlinear flows and monotone operators \cite{Brez71MMHS}, using energy methods in a systematic way 
\cite{Vazq07PMEM} and understanding the porous medium equation as a gradient flow in the $\mathrm{H}^{-1}$-Hilbert space. 
Around 25 years ago, the seminal work of Otto \cite{JKO98FPE, Ott01PME} showed that the porous medium equation can also 
be understood as a gradient flow in the space of probability measures equipped with the Wasserstein distance, thus extending 
the previous description in a flat geometry to a metric space. Reinterpreting the evolution as a flow in the curved 
Wasserstein space provided a rich and beautiful theory connecting nonlinear PDEs, evolution equation in metric spaces 
and optimal transport \cite{AGS}.
See also \cite{FreMie26?DKRF} for a variety of different gradient structures including 
the above-mentioned as special cases.

Recently, the works of Fehrman, Gess, and Heydecker \cite{fehrman2023non, gess2025porous} provided rigorously a 
third interpretation by deriving a gradient structure via large-deviation theory from an exclusion process. The 
connection between gradient systems and large-deviation theory for microscopic stochastic models goes back to Onsager's 
seminal work \cite{Onsa31RRIP,OnsMac53FIP} and was put into a wider mathematical framework by Peletier and co-workers, 
see e.g.\  \cite{ADPZ11LDPW, ADPZ13LDGF, PeReVa14LDSH, LMPR17MOGG}. 
The recent gradient structure 
derived in \cite{fehrman2023non, gess2025porous} is defined on the state space 
\[
\mathcal P(\XX) \coloneqq \Big\{ \:\rho\in \L^1(\bbT^d) \:\Big|\: \rho\geq 0, \ \int_\XX \rho \dd x =1 \;\Big\}
\]
and uses the energy 
functional $\cE$ given by the free energy of Boltzmann type and the quadratic dissipation potential $\cR$ with 
nonlinear mobility, namely 
\begin{align*}
\cE(\rho) =\int_{\bbT^{d}} \LB(\rho) \dd x \quad \text{with }\LB(\rho)\coloneqq \rho\log\rho-\rho+1\ 
   \qquad \text{and} \quad 
\cR_{\alpha}^{*}(\rho,\xi)  =\int_{\bbT^{d}}\frac{\rho^{\alpha}|\xi|^2}{2}\dd x.
\end{align*}
Note that for $\alpha>1$ the mobility function $ \rho \mapsto \rho^\alpha$ is strictly convex, so that in contrast to the concave mobility case \cite{DNS09_CVPDE,Lisini2010}, there is no induced 
Wasserstein-type metric on the space probability measures over $\bbT^d$. 
Nevertheless,
the porous medium equation can be rewritten as a gradient flow of $\calE$ and $\calR_\alpha^\ast$ in the form
\begin{align}
\label{eq:CE-intro}
\partial_t  \rho + \div j &= 0 \qquad \text{ and }\\
\label{eq:ConstRel-intro}
j &= \rmD_\xi \calR_\alpha^*(\rho,-\nabla \D\calE(\rho)).
\end{align}
The first equation is the continuity equation connecting the change of the density with a flux~$j$. A pair $( \rho,j)$ 
satisfying \eqref{eq:CE-intro} is said to lie in the space $\CE$ (cf. also Definition~\ref{def:CE_cont}).
The second equation is the constitutive relation, which relates the flux to the chemical potential $\D\calE(\rho)$ 
arising from the driving energy $\calE$. 
This characterization is indeed formally equivalent to \eqref{eq:PME-Intro}:
\begin{align*}
\partial_{t}\rho
=-\div \rmD_\xi \calR_\alpha^*(\rho,-\nabla \D\calE(\rho))
=\div\left(\rho^{\alpha}\nabla\log \rho\right)
=\frac{1}{\alpha}\Delta\rho^{\alpha}.
\end{align*}
However, the triple $(\nabla,\calE,\calR_\alpha^\ast)$ further gives rise to a  variational 
description of \eqref{eq:PME-Intro}. To see this, we introduce the (total) dissipation functional
\begin{align*}
    \calD_\alpha(\rho,j)=\int_0^T \Big(\calR_\alpha(\rho,j) + \calR_\alpha^*(\rho,-\nabla \D\calE(\rho)) \Big) \dd t,
\end{align*}
where the (primal) dissipation potential $\calR_\alpha$ is chosen such that $j\mapsto \calR_\alpha(\rho,j)$ 
is the convex conjugate of $\xi\mapsto\calR_\alpha^*(\rho,\xi)$ (see also Section~\ref{sec:Grad4RDS}).
With this, we obtain the formal equivalence of \eqref{eq:PME-Intro} with the \emph{energy-dissipation balance} given by
\begin{align*}
    \calE(\rho(T)) - \calE(\rho(0)) \overset{\eqref{eq:CE-intro}}{=} -\int_0^T \int_{\bbT^d}-\nabla \D\calE(\rho)\cdot j\dd t \overset{\eqref{eq:ConstRel-intro}}{=} -\calD_\alpha(\rho,j),
\end{align*}
where the first step follows from the chain rule and in the second step we identified \eqref{eq:ConstRel-intro} as the equality condition in the Fenchel–Young inequality.
A crucial step towards making the above rigorous is by showing that a suitable chain rule 
applies to the map $t\mapsto \calE(\rho(t))$.

In \cite{FreMie26?DKRF} it is shown that \eqref{eq:PME-Intro} can be written in EDB form for general energies 
$\cE(\rho)=\int_{\bbT^d} E(\rho)\dd x $ and dissipation potentials $\cR(\rho,j)=\int_{\bbT^d} |j|^2/(2m(\rho)) \dd x $ 
as long as the relation $ m(\rho)E''(\rho)=\rho^{\alpha-1}$ holds. However, the analysis is restricted to the case that 
$\cR$ is convex, which is equivalent to the condition that $\rho \mapsto m(\rho) $ is concave. The latter condition is 
one of the key assumptions to establish the necessary chain rule for the given gradient 
structure, see e.g.\ \cite{HMS25, mielke2025derivation,heinze2026gradient} for deriving
the chain via mollification. In the present work, we 
are able to study the much more difficult case of a convex mobility (with $\alpha>1$) by exploiting the highly non-trivial results in 
\cite{fehrman2023non, gess2025porous}. Based on this rigor, a powerful variational characterization of solutions 
of the nonlinear PDE is obtained. Indeed, for non-negative $\calE$ as is the case in this work, one immediately 
obtains that the initial energy bounds the dissipation and the final energy, and that PDE solutions are equivalently 
characterized as the minimizers of the energy-dissipation functional functional 
$\calL_\alpha(\rho,j) \coloneqq \calE(\rho(T)) - \calE(\rho(0)) + \calD_\alpha(\rho,j) \ge 0$. 

Our paper concerns a spatial discretization of \eqref{eq:PME-Intro}. A fundamental question in the numerical analysis of PDEs is how to construct spatial discretizations that faithfully retain the essential properties of the continuum problem. Finite volume schemes are particularly well suited for this purpose, as they often preserve fundamental physical structures, including conservation of mass and energy inequalities, see e.g.\ \cite{Glit08EDFE, GliGar10EBSS, BesJun14FVSK}. 

We are interested in one of the simplest and perhaps most natural finite volume discretizations for \eqref{eq:PME-Intro}.
We define the prelimit system by introducing the discrete space $\bbZ^d_N = (\bbZ/N\bbZ)^d$ as the set of discrete positions (with periodic boundary conditions) and $\Eu \coloneqq \set[\big]{e=(e_1,\ldots,e_d)^\top\in \set{0,1}^d, \sum_{l=1}^d e_l =1}$ the set of discrete directions, we consider the spatially discretized evolution equation
\begin{align}\label{eq:DiscretePME}
    \dot c_k = \frac 1\alpha N^2\sum_{e\in E} (c^\alpha_{k+e} - 2c^\alpha_k +c^\alpha_{k-e} )\tag{dPME},
\end{align}
for a vector $c\in\L^1([0,T]\ti \XN)$.
Hence, we have replaced the differential operator $\Delta$ in \eqref{eq:PME-Intro} by its well-known discrete analogue 
$(\overline\Delta \xi)_{k}= \sum_{e\in E} (\xi_{k-e}-2\xi_{k} + \xi_{k+e})$, obtaining the system of ODEs 
$\dot c = \frac{N^2}{\alpha} \overline \Delta c^\alpha $, which is also called \emph{reaction-rate equation} 
in chemistry. Here we understand the scaling factor $N^2$ as part of the reaction-rate coefficient such 
that the discrete gradient, divergence and Laplacian are unscaled.
The discrete gradient and divergence operators giving rise to $\overline\Delta$ are
\begin{align*}
    \babla\varphi_{k,e} \coloneqq \varphi_{k+e}-\varphi_k
    \qquad\text{and}\qquad
    \bdiv\xi_k \coloneqq \sum\nolimits_{e\in\Eu}(\xi_{k,e} - \xi_{k-e,e}).
\end{align*}
It is well-known that solutions of the discrete system \eqref{eq:DiscretePME} can be used to approximate solutions of the continuum equation \eqref{eq:PME-Intro} (see e.g. \cite{Eymard1998} for convergene of a finite-volume discretization on general domains). 

However, from the perspective of gradient flows, a natural question is, whether the discrete systems can be endowed with a suitable gradient structure, which in the limit recovers the gradient structure of the continuum problem.
Giving a positive answer to this question is the aim of the present work. 

Our proposed gradient structure is motivated by the interpretation of \eqref{eq:DiscretePME} as a system of chemical 
reactions for the concentration vector $c$ with an exchange of mass between two neighboring cells 
$k$ and $k+e$.
Microscopically, this corresponds to a process of nearest-neighbor-jumps, where $\alpha$ particles jump at the 
same time between $k$ and $k+e$, often written in the chemical equation 
$\alpha X_k\rightleftharpoons \alpha X_{k+e}$. This nonlinear reaction system has a gradient structure 
\cite{Mielke11GSRD, MPPR17NETP}, where the gradient and divergence 
operators are the discrete ones from before, the energy is again the (now discrete) Boltzmann entropy, and the 
dual dissipation potential is not quadratic, but of cosh-type (see 
\cite{Grme10MENT, MiPeRe14RGFL, MPPR17NETP, Peletier_Schlichting_2023}):  
\[
    \calE_N(c) \coloneqq \frac{1}{N^d}\sum_{k\in\bbZ^d_N} \LB(c_k)
    \quad \text{and}\quad  \calR_{\alpha,N}^\ast (c,\xi) \coloneqq \frac 1 {\alpha^2} \frac{1}{N^d} 
    \sum_{k\in\bbZ^d_N} \sum_{e\in \Eu} N^2 \bra[\big]{c_k c_{k+e}}^{\alpha/2}   \C^*(\alpha\, \xi_{k,e}),
\]
where $\C^*(r) \coloneqq 4\cosh(r/2)-4$, and where the factor $N^2$ in $\calR_{\alpha,N}^*$ provides the 
diffusive scaling for the limit.
Indeed, using the identity $\sqrt{ab}\cdot(\C^*)'(\log a - \log b) = a - b$ and introducing the discrete analogues of the continuity equation with a discrete flux $J$ and the constitutive relation, we find that \eqref{eq:DiscretePME} is formally equivalent to 
\begin{align*}
    \partial_tc  + \bdiv J &= 0,\\ 
    J &= \rmD_\xi \calR_{\alpha,N}^\ast(c,-\babla\rmD \calE_N(c)).
\end{align*}
In analogy to the continuum, we write $(c,J)\in\lCE_N$ for pairs defined over $\XN$ satisfying the first
equation, which is called \emph{discrete continuity equation}.
Similar to the continuum gradient system, also the discrete system satisfies a chain-rule identity 
(cf.~\cite[Prop.\,6.1]{HMS25}), allowing us to characterize solutions of \eqref{eq:DiscretePME} as curves satisfying a discrete EDB that involve the discrete dissipation functional $\calD_{\alpha,N}$ induced by $\calR_{\alpha,N}$, similar to what we saw in the continuum case above (see Section~\ref{ssec:GS_PME_disc}, below for more details).

The more precise aim of this work is to show the convergence of these discrete gradient systems towards 
the continuum gradient system. This will in particular imply the known convergence of solutions, but 
goes beyond that as it also captures thermodynamical features.
Indeed, as we have already seen in the historic discussion of \eqref{eq:PME-Intro}, the gradient 
system contains more information than the gradient flow equation and the same gradient flow 
equation can be derived from different gradient systems, each corresponding to a different physical 
setting (see e.g.\ \cite{PeReVa14LDSH, FreMie26?DKRF}). 

We choose a notion of convergence, which is a refinement of the notion of evolutionary $\Gamma$-convergence 
for gradient systems (as defined in \cite{SandierSerfaty, Miel16EGCG}), namely 
\emph{convergence in the sense of the energy-dissipation principle} (in short, \emph{EDP-convergence}), 
cf.\ \cite{LMPR17MOGG, DoFrMi19GSWE, MiMoPe21EFED}. 
While for evolutionary $\Gamma$-convergence one is mainly working on solutions of the gradient-flow
equations and the final gradient structure has to be known in advance, the philosophy of EDP-convergence is 
quite different: one studies $\Gamma$-convergence of $\cE_N$ and $\cD_{N}$ for $N\to \infty$ to identify 
the limiting gradient structure $(\cE_\text{eff}, \cR_\text{eff})$ without any reference of the solutions 
of the involved gradient flows. In this process (microscopic) information of the energy $\big(\cE_N\big)_N$ 
may migrate into the effective dissipation potential $\cR_\text{eff}$, which may differ from the $\Gamma$-limit 
$\cR_\infty$ from $\cR_N \overset\Gamma\to \cR_\infty$. See \cite{LMPR17MOGG, FreMie26?DKRF} 
for a case, where all $\cR_N$ are quadratic, but $\cR_\text{eff} $ contains a cosh-type part. 
We refer to \cite{DoFrMi19GSWE, Step21EDPLRDS, FreLie21EDTS, MiPeSt21EDPC, HMS25, mielke2025derivation} for 
further applications of EDP-convergence.

Our adaptation also takes into account that the prelimit state spaces are not fixed, but change with $N$. 
Moreover, as we already saw, our gradient flow formulations explicitly contain the gradient and 
divergence operators giving rise to the continuity equation.
With this, we follow the notion \emph{gradient systems in continuity equation format} as introduced 
in \cite{Peletier_Schlichting_2023}.

In total, this leads to the following strategy to show the convergence:
Starting from a family of pairs $(c^N,J^N)\in\lCE_N$ satisfying a priori bounds on energy and dissipation, our first step is to obtain a compactness result that gives us a candidate limit pair $(\rho,j)$.

To this end, due to the $N$-dependence of the discrete state spaces, we first must find a shared space, in which all the prelimit pairs can be made sense of together so that we can then hope to obtain compactness.
This space will be the $N$-independent limit space $\CE$.
In practice, we construct embeddings $\iota_N=(\bar\iota_N,\hat\iota_N)$, where $\bar\iota_N:\calM(\XN)\to\calM(\XX)$ has a dual coarse graining map $\bar\iota_N^\ast:\rm\rmC(\XX)\to\rm\rmC(\YY)$, and where $\hat\iota_N:\calM(\YN)\to\calM(\YY)$ satisfies the compatibility condition
$\skp{J^N,\babla\bar\iota_N^\ast\varphi}_N = \skp{\hat\iota_N J_N,\nabla\varphi}$.
This ensures that indeed $\iota_N(\lCE_N) \subset \CE$.
We then show that for each family $(c^N,J^N)_{N\in\bbN}$ with $(c^N,J^N)\in\lCE_N$ and satisfying uniform a priori bounds on energy and dissipation, there exists $(\rho,j)\in\CE$ s.t. $\iota_N(c^N,J^N) \to (\rho,j)$ in a suitable sense.

Now, we may follow the classical proof strategy for $\Gamma$-convergence, first showing for curves with bounded initial energy and converging after embedding as above, that we have the liminf inequalities 
\begin{equation*}
    \liminf_{N\to\infty} \calD_{\alpha,N}(c^N,J^N)\geq \calD_\alpha(\rho,j) \quad 
    \text{and }\quad \liminf_{N\to\infty} \calE_N(c^N(t))\geq \calE(\rho(t))
    \text{ for all } t\in[0,T].
\end{equation*}
In a second step, we then construct for each pair $(\rho,j)\in\CE$ with bounded energy and dissipation a recovery sequence $(c^N,J^N)_{N\in\bbN}$ with $(c^N,J^N)\in\lCE_N$ and $\iota_N(c^N,J^N) \to (\rho,j)$ in the previous sense, which satisfies the limsup inequalities
\begin{equation*}
    \limsup_{N\to\infty}\calD_{\alpha,N}(c^N,J^N) \le\calD_\alpha(\rho,j)
    \quad \text{and} \quad
    \limsup_{N\to\infty}\calE_N(c^N(t)) \le \calE(\rho(t)) \text{ for all } t\in[0,T].  
\end{equation*}
This construction relies crucially on approximation results established in \cite{fehrman2023non}.
Rigorously following the above strategy leads to the main result stated in Theorem~\ref{thm:Convergence}.

In combination with the chain-rule identities for both the prelimit and limit gradient systems the above result in particular implies that for initial data satisfying well-preparedness conditions $\bar\iota_N c^N_0 \to \rho_0$ and $\calE_N(c^N_0) \to \calE(\rho_0)$ that solutions $c$ of \eqref{eq:DiscretePME} with $c(0)=c_0$ converge to a solution $\rho$ of \eqref{eq:PME-Intro} with $\rho(0) = \rho_0$, see Corollary \ref{cor:conv_sol}.

Our result establishes the rigorous convergence of the dynamical variational structure of a chemical reaction system to the gradient structure associated with \eqref{eq:PME-Intro}. Remarkably, the standard finite-volume discretization, once formulated in a non-metric, cosh-type gradient structure, converges, while preserving the fundamental energetic and dissipative features, and, as a consequence, identifies the limiting non-metric gradient structure with the one introduced by Fehrman, Gess, and Heydecker \cite{fehrman2023non,gess2025porous}.

\paragraph{Our work is structured as follows.}
In Section~\ref{sec:Grad4RDS} we introduce the continuum and discrete gradient systems, including relevant preliminary results in Sections~\ref{ssec:GS_PME_cont} and~\ref{ssec:GS_PME_disc}, respectively.
We then introduce the embedding linking the two models and state our main result on 
EDP-convergence in Section~\ref{ssec:Gamma-limit}.

In Section~\ref{sec:chain-rule} we recall the chain-rule identity shown in \cite{fehrman2023non,gess2025porous} and make the necessary adaptations to fit it into our framework.

Section~\ref{sec:ProofConvergence} contains the proof of our main result. 
We prove (strong) compactness of the embedded curves using a discrete Poincar\'e inequality and 
an Aubin-Lions-type argument in Section~\ref{ssec:EstimComp}.
In Section~\ref{ssec:LowLimDiss} we then show the lower limit inequality, which in particular contains a transition from the non-quadratic prelimit structure to the quadratic limit structure.
Finally, in Section~\ref{ssec:Recovery}, we construct a recovery sequence, building on and slightly extending a regularization result of \cite{fehrman2023non}.

In Section~\ref{sec:ExtensionDrift} we conclude this paper with a discussion on how a drift potential may be included into our framework.
Interestingly, with our choice of gradient system this drift is multiplied on the equation level by a nonlinear mobility.

\section{Gradient systems and convergence result}\label{s:GSRDS}
\label{sec:Grad4RDS}

\subsection{Continuum porous medium equation}\label{ssec:GS_PME_cont}

We present the gradient structure for the porous medium equation on the continuous torus $\bbT^d$; as a short-hand we will use the name ``\emph{continuum system}''.   The base spaces we consider are $X\coloneqq \bbT^d$ and $Y\coloneqq (\bbT^d,\R^d)$.

For $\varphi\in \rm\rmC(\XX)$, $u\in \calM(\XX)$, $\xi\in \rmC\YYY$, and $j\in \calM\YYY$, we use the dual pairings
\begin{align*}
    \langle\varphi,u\rangle
    &\coloneqq \int_{\bbT^d} \varphi(x) \dd u(x)  
    \quad\text{ and }\quad 
    \langle\xi, j  \rangle
    \coloneqq \int_{\bbT^d} \xi(x)\cdot \dd j(x) 
    = \int_{\bbT^d} \sum_{l=1}^d\xi_l(x) \dd j_l(x) .  
\end{align*}

The continuum gradient and divergence operators we consider are the (classical) gradient and divergence operators 
$\nabla:\rmC^\infty_c(\XX) \to \rmC^\infty_c\YYY$ and $\divCDiff: \rmC^\infty_c\YYY \to \rmC^\infty_c(\XX)$ given by 
\begin{align*}
    \nabla\varphi \coloneqq (\partial_{x_l}\varphi)_{l=1,\ldots,d}
    \qquad\text{and}\qquad
    \divCDiff\xi \coloneqq \sum_{l=1}^d\partial_{x_l}\xi_l. 
\end{align*}

\begin{definition}[Continuity equation]\label{def:CE_cont}
    The operator $\nabla$ gives rise to the continuity equation
    \begin{align*}
        \partial_t \rho + \mathrm{div} j = 0.
    \end{align*}
    We denote by $\CE$ the set of couples $(\rho,j)\in\AC([0,T];\calM_+(\XX)) \ti  \rmL^1([0,T];\calM\YYY)$ 
    satisfying for all $\varphi\in \rmC^1(\XX)$ and a.e.\ $t\in[0,T]$
    \begin{align*}
        \frac{\rmd}{\rmd t}\pra[\bigg]{\int_{\bbT^d}\varphi \dd \rho } 
        = \int_{\bbT^d} \nabla\varphi \cdot \dd j .
    \end{align*}
\end{definition}

 It is important here to recall that the absolute continuity in 
$\AC([0,T];\calM_+(\XX))$ has to be understood with respect to a metric generating 
the narrow topology in $\calM_+(\XX)$, e.g., in duality with Lipschitz functions.
Moreover, $ \rmL^1([0,T];\calM\YYY)$ is meant to contain weakly measurable functions s.t. $t\mapsto \|j(t)\|_{\calM\YYY} \in \rmL^1([0,T])$. 
By \cite[Lem.\,8.1.2]{AGS} the above definition is then well-posed.

Clearly the evolution equations preserve the total mass, which we normalize to one. As our the state space, we have the space of probability measures $\calP(\bbT^d)$.
Elements of the state space $\calP(\XX)$ will be denoted by $\rho$ and sometimes called \emph{(continuum) concentrations}. 
In our situation these measures will always have a densitiy w.r.t.\ the Lebesgue measure on $\bbT^d$, which (slightly abusing notation) will also be denoted by $\rho$. 

As driving functional of the gradient flow we consider the free energy of Boltzmann type: 
\begin{equation}\label{eq:torus_energy}
    \cE(\rho) =\int_{\bbT^d} \LB(\rho) \dd x = \int_{\bbT^d} \rho\log \rho -\rho + 1 \dd x.
\end{equation}
Next, for fixed $\alpha > 0$ we introduce the \emph{(continuum) dual dissipation potential} $\calR_\alpha^\ast: \calM_+(\XX)\times \rmC\YYY\to[0,\infty)$, which is given for $\rho \in\calM_+(\XX)$ and $\xi \in \rmC\YYY$ by
\begin{align*}
    \calR_\alpha^\ast (\rho,\xi) &\coloneqq \frac{1}{2} \int_{\bbT^d}\abs{\xi}^2\rho^\alpha\dd x.
\end{align*}
With the above objects in place, we define the gradient system in continuity equation format $(X,Y,\nabla,\calE,\calR_\alpha^\ast)$, which formally provides the porous medium equation in terms of the continuity equation and the constitutive relation
\begin{align*}
\left.\begin{aligned} &\partial_t\rho  + \div j = 0\\
& j = \rmD_\xi \calR_\alpha^*(\rho,-    
\nabla\D\calE(\rho)) = -\rho^\alpha \nabla \log\rho \;    
\end{aligned} \right\}
\quad \Longrightarrow \quad \partial_t \rho = \div (\rho^\alpha \nabla \log \rho) = \frac 1 \alpha \Delta \rho^\alpha.
\end{align*}
For the variational characterization we next introduce the dissipation functional as a sum of $\calR_\alpha\oplus\calR_\alpha^*$, where the primal dissipation potential $\calR_\alpha: \calM_+(\XX)\times \calM\YYY\to[0,\infty)$, is given as the convex conjugate of $\calR_\alpha^\ast$ with respect to the second argument. For $\rho>0$ smooth, the dual dissipation potential induces a slope term by the relation $\calS_\alpha(\rho)=\calR_\alpha^\ast(\rho,-\nabla\rmD \calE(\rho))$. This definition can then be extended to all $\rho\in\calM_+(\XX)$ (cf.\ \cite[(3.24)]{heinze2024gradient}) yielding the relaxed slope.
\begin{definition}[Energy-dissipation functional]\label{def:EDF_cont}
    We introduce the dissipation functional $\calD_\alpha:\rmL^1([0,T];\calM_+(\XX)\times \calM\YYY) \to \R$ by
    \begin{align}\label{eq:ContinuousD}
        \calD_\alpha(\rho,j) \coloneqq \int_0^T\{\calR_\alpha(\rho(t),j(t)) + \calS_\alpha(\rho(t))\} \dd t,
    \end{align}
    where the relaxed slope $\calS_\alpha:\calM_+(\XX)\to[0,\infty)$ is defined by\footnote{Note that throughout the paper, powers always act before the differential operator, i.e., $\nabla \rho^{\alpha/2}=\nabla(\rho^{\alpha/2})$.}
    \begin{align*}
        \calS_\alpha(\rho) &\coloneqq  \frac12 \int_{\bbT^d}\abs[\bigg]{\frac{2}{\alpha}\nabla \rho^{\alpha/2}}^2\dd x,
    \end{align*}
    and, moreover, the primal dissipation potential $\calR_\alpha: \calM_+(\XX)\times \calM\YYY\to[0,\infty)$ is defined for $\rho \in\calM_+(\XX)$ and $j \in \calM\YYY$ by
    \begin{align*}
        \calR_\alpha(\rho,j)&\coloneqq 
        \begin{cases}
            \frac{1}{2 }\int_{\bbT^d} \big|\rho^{-\alpha/2} j \big|^2 
            \dd x  &\text{for } j = j\dd x\ll \rho^{\alpha/2} \scrL^d,\\
            \infty & \text{otherwise}.
        \end{cases}
    \end{align*}
    where we again 
    identify measures by their Lebesgue densities. Furthermore, we introduce the energy-dissipation functional
    \begin{align*}
        \calL_\alpha(\rho,j) \coloneqq \calE(\rho(T))- \calE(\rho(0)) + \calD_\alpha(\rho,j).
    \end{align*}
\end{definition}

We conclude this section by stating the chain rule for the continuum system, which formally is obtained 
by using $\nabla\rmD\calE(\rho)$ as a test function in the continuity equation.
Our proof is a simple adaptation of highly non-trivial results shown in \cite{fehrman2023non, gess2025porous}.
The proof is content of Section~\ref{sec:chain-rule} (see Theorem \ref{thm:chain_rule}), where 
we also summarize the strategy of \cite{gess2025porous} in more detail.

The main idea of the following version of the chain rule is that $\cD_\alpha(\rho) = \int_0^T\cR_\alpha(\rho) 
+\cS_\alpha(\rho) \dd t<\infty $ implies that $\nabla \rho^{\alpha/2}$ as well as $\rho^{-\alpha/2} j $ lie in 
$\rmL^2\big([0,T];\rmL^2(\bbT^d;\R^d)\big)$, which provides a perfect duality. 
In particular, this implies that $j$ vanishes a.e.\ on $\set{\rho = 0}$, allowing us to give meaning to the dual product $\langle \nabla \rmD\cE(\rho), j \rangle = \langle \nabla\log\rho,j\rangle = \langle \tfrac{2}{\alpha}\nabla \rho^{\alpha/2}, \rho^{-\alpha/2} j\rangle$.

\begin{theorem}[Chain-rule identity for continuum system]
\label{thm:CRContinuous}
Let $\alpha\ge 1$.
Consider a curve $(\rho,j)\in\CE$ with
$\esssup_{t\in[0,T]}\calE(\rho(t)) <\infty$ and $\calD_\alpha(\rho,j) <\infty$. Then, for every $0\le s < t\le T$ it holds
\begin{align}\label{eq:chain-rule_continuum}
    \calE(\rho(t)) - \calE(\rho(s)) = \int_s^t \int_{\bbT^d} 
    \frac2\alpha \nabla\rho^{\alpha/2} \cdot \rho^{-\alpha/2} j \dd x \ \dd r . 
\end{align}
\end{theorem}

The chain rule allows us to identify the unique weak solution of the PDE \eqref{eq:PME-Intro} with minimizers of energy-dissipation functional.
In doing so, it also characterizes the optimal fluxes.
\begin{corollary}\label{cor:ContSolutions}
    Let $\rho \in \AC([0,T];\calP(\XX))$ with $\rho(0)\in\mathrm{dom}(\calE)$.
    Then, the following are equivalent:
    \begin{enumerate}[(i)]
        \item\label{item:PDE-solution} $\rho$ is the weak solution of \eqref{eq:PME-Intro};
        \item\label{item:const-rel} $(\rho,j)\in\CE$ where $j$ satisfies the 
        constitutive relation $j=-\tfrac 2 \alpha \rho^{\alpha/2}\nabla \rho^{\alpha/2}$  a.e.\ on $[0,T]\times\XX$;
        \item\label{item:EDB} There exists $j\in\calM\YYY$ such that $(\rho,j)\in\CE$ and $\calL_\alpha(\rho,j) = 0$.
    \end{enumerate}
\end{corollary}
\begin{proof}
The equivalence of \eqref{item:PDE-solution} and \eqref{item:const-rel} is immediate.
    
To establish the equivalence of \eqref{item:const-rel} and \eqref{item:EDB} we define 
$\theta= \rho^{-\alpha /2} j$ and $\Phi= \frac2\alpha \nabla \rho^{\alpha/2}$. By the definitions 
$\cR_\alpha(\rho)=\iint \frac12|\theta|^2\dd x \dd t$ and $\cS_\alpha(\rho)
= \iint \frac12|\Phi|^2 \dd x \dd t$ and the chain rule \eqref{eq:chain-rule_continuum} we find 
\begin{align*} 
\calL_\alpha(\rho,j) &= \cE(\rho(T)) - \cE(\rho(0)) + \cR_\alpha(\rho) + \cS_\alpha(\rho)
 \\
 & =\iint \theta\cdot \Phi \dd x \dd t +  \iint \frac12|\theta|^2 \dd x \dd t
     + \iint \frac12|\Phi|^2 \dd x \dd t = \iint \frac12\big|\theta + \Phi\big|^2 \dd x \dd t.
\end{align*}
Thus, we see that $\calL_\alpha(\rho,j)=0$ is equivalent to $\theta = - \Phi$, which is the desired result.
\end{proof}

\subsection{Discrete porous medium equation}\label{ssec:GS_PME_disc}

We present the gradient structure for the spatially discrete reaction
system with fixed $N\in\bbN$. Denoting $\bbZ^d_N = (\bbZ/N\bbZ)^d$ the set of 
discrete positions (with periodic boundary conditions), 
and $\Eu \coloneqq \set[\big]{e=(e_1,\ldots,e_d)^\top\in \set{0,1}^d, \sum_{l=1}^d e_l =1}$ the set of discrete directions, we introduce the spaces $X_N\coloneqq\bbZ^d_N$ and $Y_N\coloneqq\bbZ^d_N\times\Eu$.

We normalize all the dual products on $\XN$ and $\YN$ by a factor $1/N^d$, and for $\varphi\in \rmC(\XN)$, $u\in \calM(\XN)$, $\xi\in \rmC(\YN)$, and $j\in \calM(\YN)$ we set
\begin{align*}
    \langle \varphi, u\rangle_N \coloneqq \frac{1}{N^d}\sum_{k\in\bbZ^d_N}  \varphi_k u_k
    \qquad \text{and}\qquad
    \langle \xi, j\rangle_N \coloneqq \frac{1}{N^d}\sum_{k\in\bbZ^d_N}\sum_{e\in\Eu}  \xi_{k,e} j_{k,e}.
\end{align*}
In the definitions of $\calM(\XN)$ and $\calM(\YN)$ the domains $\XN$ and $\YN$ 
are finite sets, such that the topology for the measure spaces is trivial, e.g.\ 
$\calM(\XN) \simeq \R^{N^d}$.

We will also use the same normalization by $1/N^d$ also for the Lebesgue spaces $\rmL^p(\XN)$ 
and $\rmL^p(\YN)$, i.e., for $p\geq 1$ we have
\[
\|\varphi\|_{\L^p(\bbZ^d_N)}^p \coloneqq \frac{1}{N^d}\sum_{k\in\bbZ^d_N}  |\varphi_k|^p
\quad \text{and} \quad  
\|\xi\|_{\L^p(\bbZ^d_N\ti E)}^p \coloneqq \frac{1}{N^d}\sum_{k\in\bbZ^d_N}\sum_{e\in\Eu}  |\xi_{k,e}|^p.
\]

We define the \emph{discrete gradient} $\babla:\rmC^\infty_c(\XN) \to \rmC^\infty_c(\YN)$ and its negative dual, the \emph{discrete divergence}, $\bdiv:(\rmC^\infty_c(\YN))^* \to (\rmC^\infty_c(\XN))^*$ by
\begin{align*}
    \babla\varphi_{k,e} \coloneqq \varphi_{k+e}-\varphi_k
    \qquad\text{and}\qquad
    \bdiv\xi_k \coloneqq \sum\nolimits_{e\in\Eu}(\xi_{k,e} - \xi_{k-e,e}).
\end{align*}
\begin{definition}[Discrete continuity equation]\label{def:CE_disc}
    The operator $\babla$ gives rise to the continuity equation
    \begin{align*}
        \dot c +\bdiv J = 0 \quad \Leftrightarrow\quad \forall \varphi\in \rmC(\XN), \text{a.e. } t\in[0,T]:\quad \frac{\rmd}{\rmd t}\sum_{k\in\bbZ^d_N}\varphi_k c_k = \sum_{k\in\bbZ^d_N}\sum_{e\in\Eu}(\babla\varphi)_{k,e} J_{k,e}.
    \end{align*} 
    We denote by $\lCE_N$ the set of pairs $(c,J)\in\AC([0,T];\calM(\XN))\times \rmL^1([0,T];\calM(\YN))$ satisfying the above equation. 
\end{definition}

We also introduce $\calP(\bbZ_N^d)\coloneqq\{c\in\calM_+(\bbZ_N^d): c(\bbZ_N^d)=1\}$. 
Elements of the state space $\calP(\XN)$ are denoted by $c=(c_k)_{k\in\bbZ^d_N}$ and will be called \textit{(discrete) concentrations}. 

The driving energy functional will be the free energy of Boltzmann type given by
\begin{equation}\label{eq:discrete_energy}
    \calE_N(c) \coloneqq \frac{1}{N^d}\sum_{k\in\bbZ^d_N}c_k\log c_k - c_k + 1 = \frac{1}{N^d}\sum_{k\in\bbZ^d_N}c_k\log c_k.
\end{equation}
We refer to Section \ref{sec:ExtensionDrift} to the case where the reference measure is not homogeneous.

The \emph{discrete dual dissipation potential} $\calR_{\alpha,N}^\ast: \calP(\XN)\times \rmC(\YN) 
\to[0, \infty)$ is defined for $c \in\calP(\XN)$ and 
$\xi \in \rmC(\YN)$ by
\begin{align*}
    \calR_{\alpha,N}^\ast (c,\xi) &\coloneqq \frac 1 {\alpha^2} \frac{1}{N^d} \sum_{k\in\bbZ^d_N} \sum_{e\in \Eu} N^2 \bra[\big]{c_k c_{k+e}}^{\alpha/2}    \C^*(\alpha\, \xi_{k,e}),
\end{align*}
where $\C^*(r) \coloneqq 4\cosh(r/2)-4$. Here $\alpha\geq 1$ is the stoichiometric coefficient 
giving the nonlinearity of the reactions, and the scaling factor $N^2$ will provide the 
continuum diffusion in the limit $N\to \infty$.  

The previously defined objects form the discrete gradient system 
$(\XN,\YN,\babla,\calE_N,\calR_{\alpha,N}^\ast)$, which for $c>0$ provides the following 
corresponding gradient flow equation, the discrete porous medium equation,
\begin{align*}
\begin{rcases} \partial_tc  &+ \bdiv J = 0\\
J &= \rmD_\xi \calR_{\alpha,N}^\ast(c,-\babla\rmD \calE_N(c)) \quad 
 \end{rcases} \quad \Rightarrow \quad \partial_t c_k = \frac 1 {\alpha} N^2\sum_{e\in\Eu} 
 \big(c_{k+e}^\alpha {-}  2 c_k^\alpha {+} c_{k-e}^\alpha \big),
\end{align*}
where we have used $\sqrt{ab}\cdot(\C^*)'(\log a - \log b) = a - b$.

For the variational characterization, we introduce the dissipation functional as a sum of the
pair of Legendre duals, namely $\calR_{\alpha,N}\oplus\calR_{\alpha,N}^*$. 
Furthermore, under the same positivity assumption, the dual dissipation potential induces a 
slope term by the relation $\calS_{\alpha,N}(c)=\calR_{\alpha,N}^\ast(c,-\babla\rmD \calE_N(c))$. 
This definition can then be extended to all  $c\in\calP(\XN)$ (cf.\ \cite[Rem.\,3.7]{lam2024variational}) 
by exploiting the identity 
\begin{align*}
    \sqrt{ab}\cdot\C^*(\log a- \log b) = 2\abs[\big]{\sqrt{a} - \sqrt{b}}^2.
\end{align*}
This motivates the definition of the so-called \textit{relaxed slope} $ \cS_{\alpha,N}$. By the Fenchel-Legendre transform we obtain the primal dissipation potential $\cR_{\alpha,N}$.

\begin{definition}[Energy-dissipation functional]\label{def:EDF_disc}
    We introduce the dissipation functional $\calD_{\alpha,N}:\rmL^1([0,T];\calP(\XN)\times \calM(\YN)) \to [0,\infty]$ by
    \begin{align}\label{eq:DiscreteD}
        \calD_{\alpha,N}(c,J) \coloneqq \int_0^T \!\! \Big(\calR_{\alpha,N}(c(t),J(t))
          + \calS_{\alpha,N}(c(t)) \Big)  \dd t,
    \end{align}
    where the \textit{relaxed slope} $\calS_{\alpha,N}:\calP(\XN)\to[0,\infty)$ is defined by
\begin{align}\label{eq:DiscreteSlope}
        \calS_{\alpha,N}(c) &\coloneqq \frac{1}{N^d} \sum_{k\in\bbZ^d_N} \sum_{e\in \Eu} \frac{2}{\alpha^2} N^2  \big( (c_{k+e})^{\alpha/2} - (c_k)^{\alpha/2}\big)^2,
    \end{align}
    and, moreover, the primal dissipation potential $\calR_{\alpha,N}: \calP(\XN)\times \calM(\YN) \to[0,\infty)$ for $c \in\calP(\XN)$ and 
    $J \in \calM(\YN)$ is given by
    \begin{align*}
        \calR_{\alpha,N}(c,J) &\coloneqq \frac{1}{\alpha^2}\frac{1}{N^d}\sum_{k\in\bbZ^d_N} 
         \sum_{e\in \Eu}  \CC\!\left(\alpha J_{k,e}  \middle| 
         N^2 (c_k c_{k+e})^{\alpha/2} \right),
    \end{align*}
    where we denoted by $\CC$ the perspective function of $\C$ defined by $\CC(a|b) = b\!\;\C(a/b)$ 
    for $b>0$ and $\CC(a|0)=0$ for $a=0$ and $+\infty$ for $a\neq 0$. 
    Furthermore, we introduce the energy-dissipation functional
    \begin{align*}
        \calL_{\alpha,N}(c,J) \coloneqq \calE_N(c(T))- \calE_N(c(0)) + \calD_{\alpha,N}(c,J).
    \end{align*}
\end{definition}

Note that $\calR_{\alpha,N}$ is the convex conjugate of $\calR_{\alpha,N}^\ast$ with respect to 
the second argument. Indeed, this follows from the duality of 
$\frac{\sigma}{\alpha^2} \C^*(\alpha\,\cdot)$ and 
$\tfrac 1 \alpha \CC(\cdot|\tfrac \sigma \alpha) = \tfrac{1}{\alpha^2}\CC(\alpha \cdot |\sigma)$. 

We conclude this section by stating the chain rule for the discrete system and identifying 
different notions of solution for the discrete PME.
Following \cite{PRST22, HMS25} we 
define $ \skp{ \rmD \calE_N(c) ,\dot c} \coloneqq \sum_{k\in \bbZ^d_N} B(c_k,\dot c_k) $ with 
$B(a,v)\coloneqq v\log a$  for $a>0$ and $B(a,v)\coloneqq 0$ for $a=0$. The following chain-rule identity 
from \cite[Prop.\,6.1]{HMS25} relies on the non-trivial fact that $\cD_{\alpha,N}(c,J)<\infty$ 
and $(c,J)\in \lCE_N$ implies that $t\mapsto \skp{ \rmD \calE_N(c(t)), \dot c(t)}$ 
lies in $\rmL^1([0,T])$. 

\begin{theorem}[Chain rule for discrete system and existence of solution]
\label{thm:CRDiscrete}
Let $\alpha> 0$ and $N\in\bbN$.
Consider a curve $(c,J)\in\lCE_N$ with
$\esssup_{t\in[0,T]}\calE_N(c(t)) <\infty$ and $\calD_{\alpha,N}(c,J) <\infty$. 
Then, for every $0\le s < t\le T$ it holds
\begin{align*}
    \calE_N(c(t)) - \calE_N(c(s)) = \int_s^t
    \skp{\rmD\calE_N(c(\tau)), \dot c(\tau)} \dd\tau. 
\end{align*}
In particular, for $c\in \AC([0,T];\calP(\XN))$ with $c(0)\in \dom(\calE_N)$ there exists 
a unique solution for \eqref{eq:DiscretePME} in one of the following equivalent senses:
\begin{enumerate}[(i)]
  \item\label{item:disc-ODE-solution} $c$ is the ODE solution of \eqref{eq:DiscretePME};
  \item\label{item:disc-const-rel} $(c,J)\in\lCE_N$ the flux satisfies a.e. on $[0,T]$ 
     the kinetic relation $J=-\tfrac 1 \alpha N^2 \babla c^{\alpha/2}$;
  \item\label{item:disc-EDB} There exists $J\in\calM(\YN)$ s.t. $(c,J)\in\lCE_N$
      and $\calL_{\alpha,N}(c,J) = 0$.
\end{enumerate}
\end{theorem}
\begin{proof}
    The chain-rule identity and equivalence of \eqref{item:disc-ODE-solution} -- \eqref{item:disc-EDB} is a special case of \cite[Prop.\,6.1]{HMS25}.
    The well-posedness of the finite ODE system \eqref{eq:DiscretePME} follows from standard theory, 
    where we used $\alpha \geq 1$ such that local Lipschitz continuity holds.
\end{proof}

\begin{remark}\label{rem:alternative_GS}
    We remark that there exists an equivalent gradient structure for the discrete equation 
    \eqref{eq:DiscretePME},  
    describing the evolution of densities $c_k$ of species $X_k$ residing at position $k\in \bbZ^d_N$ and 
    undergoing interchange reactions with neighboring species of the type 
    $ \alpha X_k \rightleftharpoons \alpha X_{k+e}$. 

    Indeed, instead of considering as abstract gradient and divergence operators the discrete gradient 
    and the discrete divergence, one may also introduce the \emph{Wegscheider matrix} 
    $\Gamma_\alpha:\rmC^\infty_c(\XN) \to \rmC^\infty_c(\YN)$ given by
    \begin{align*}
        \Gamma_\alpha\varphi \coloneqq \alpha\babla \varphi
        \qquad\text{with (positive) dual}\qquad
        \Gamma_\alpha^\ast\xi = - \alpha\bdiv\xi.
    \end{align*}
    Hence, as is more common in chemical reaction network modeling, the stoichiometric 
    coefficient $\alpha$ is part of $\Gamma_\alpha$.
    One combines this with the dual dissipation potential
    \begin{align*}
        \bar\calR_N^\ast (c,\xi) &\coloneqq \frac 1 {\alpha^2}\frac{1}{N^d} \sum_{k\in\bbZ^d_N} 
        \sum_{e\in \Eu} N^2 \bra{c_k c_{k+e}}^{\alpha/2} \C^*(\xi_{k,e}),
    \end{align*}
    i.e., without the factor $\alpha$ inside $\C^\ast$ and one factor $\alpha$ less in 
    the denominator of $\cR^*_{\alpha,N}$. 

    Together these choices give rise to the gradient system $(\XN,\YN,\Gamma_\alpha,\calE_N,
    \bar\calR_N^\ast)$, which differs from $(\XN,\YN,\babla,\calE_N,\calR_{\alpha,N}^\ast)$ 
    only by a factor $\alpha$ in the constitutive relation, and gives rise to the same 
    gradient-flow equation \eqref{eq:DiscretePME}.
\end{remark}

\subsection{Discrete-to-continuum convergence}
\label{ssec:Gamma-limit} 

Having defined the continuum and discrete gradient systems, in this section we state our main result, the convergence of the discrete system to the continuum system.
To this end, we first construct the embeddings connecting the prelimit spaces to the limit space.

\begin{definition}[Embedding and discretization operators]\label{def:const_embedding}
    We introduce for each $k\in\bbZ^d_N$ the cube 
    \begin{align*}
        Q^N_k \coloneqq \set{x\in\bbT^d: x_l \in [k_l/N,(k_l+1)/N), l=1,\ldots,d}.
    \end{align*}
    Next, we define the embedding operator $\bar\iota_N:\calM(\XN)\to \calM(\XX)$ by
    \begin{align*}
        \bar\iota_N (c)(x) &\coloneqq \rho(x) \coloneqq \sum_{k\in\bbZ^d_N} c_k\one_{Q^N_k}(x).
    \end{align*} 
Dual to it, we introduce the discretization operator $\bar\iota^*_N:\rm\rmC(\XX)\to \rmC(\XN)$ 
by setting
\begin{align*}    \bar\iota^*_N\xi_k\coloneqq(\bar\iota^*_N\xi)_k&\coloneqq N^d\int_{Q^N_k} \xi\dd x.
\end{align*}
For the diffusive fluxes we introduce $\hat\iota_N:\calM_+(\YN) 
\to \calM_+\YYY$ defined by
\begin{subequations}
    \label{eq:def.jotaFlux}
\begin{equation}
    \label{eq:def.iotaFlux.diff}
         \hat\iota_N J(x)\coloneqq j(x) = (j_{e_1}(x),\ldots,j_{e_d}(x))^\top
\end{equation}
where for $e\in E$ we interpolate piecewise affinely
\begin{align}
    \label{eq:def.iotaFlux.diff.1D}
        j_e(x)
        &\coloneqq \frac{1}{N} \sum_{k\in\bbZ^d_N}\bigg(\int_0^1\one_{Q^N_{k+\theta e}}(x)\dd \theta\bigg) J_{k,e}\\
        \notag
        &= \frac1N\sum_{k\in\bbZ^d_N} \one_{Q^N_k}(x)\bra[\big]{J_{k-e,e}(1-(N x-k)\cdot e) + J_{k,e}(N x-k)\cdot e }.
\end{align}     
\end{subequations}
\end{definition}
Using the above embedding operator is is clear that $\calE_N(c) = \mathcal{E}(\bar\iota_N(c))$ and analogous identities hold for other integral functionals as well. 
Moreover, by definition we have for all $e\in\Eu$ the estimate
\begin{align*}
    \int_{\bbT^d}\abs{j_e}(x)\dd x\le \frac{1}{N} \int_0^1\sum_{k\in\bbZ^d_N}\int_{\bbT^d}\one_{Q^N_{j+e\theta}}(x)\dd x\dd \theta \abs{J_{k,e}} 
    \leq 
    \frac{1}{N^d}\sum_{k\in\bbZ^d_N}\frac{\abs{J_{k,e}}}{N}.
\end{align*}

The following lemma uses the embeddings defined above to connect the discrete and continuum continuity equations (recall $\lCE_N$ from Definition \ref{def:CE_disc}). 
\begin{lemma}[{\cite[Lem.~3.16]{HMS25}}]
\label{lem:CE.DiscCont}
    For each $c\in\calP(\XN)$, $\varphi\in \rm\rmC(\XX)$, it holds $
        \langle\bar\iota_N c,\varphi\rangle =\langle c,\bar\iota_N^* \varphi\rangle_N $.
    Furthermore, we have for each $J\in\calM(\YN)$, $\varphi\in \rm\rmC(\XX)$ that
    \begin{align*}
        \langle\hat\iota_N J,\nabla\varphi\rangle =\langle J,\babla\bar\iota_N^* \varphi\rangle_N.
    \end{align*}
    In particular, it holds $(c,J)\in\lCE_N$ if and only if $(\bar\iota_N c,\hat\iota_N J) \in\CE$.
\end{lemma}

Having fixed the assumptions, we now state the convergence of the discrete gradient systems to the continuum gradient system. 

\begin{theorem}[EDP convergence of gradient systems]
\label{thm:Convergence}
Define the discrete and continuous energy functionals by \eqref{eq:torus_energy} and \eqref{eq:discrete_energy}, respectively, and the discrete and continuous dissipation functionals by \eqref{eq:ContinuousD} and \eqref{eq:DiscreteD}, respectively. 

Then, the sequence of discrete gradient systems $(\bbZ^d_N,\bbZ^d_N\times\Eu,\babla,\calE_N,\calR^*_{\alpha,N})$ EDP-converges to the continuum gradient system $(\bbT^d,(\bbT^d,\R^d),\nabla,\calE,\calR^*_\alpha)$ in the following sense:
\begin{enumerate}[(i)]
    \item For all sequences $(c^N,J^N)\in\overline{\CE}_N$ 
    satisfying 
    $\sup_{N\in\bbN}\esssup_{t\in[0,T]}\calE_N(c^N(t))<\infty$ and $\sup_{N\in\bbN}\cD_{\alpha,N}(c^N,J^N) <\infty$,
    there exists $(\rho,j)\in\CE$ with 
         $j\in\rmL^1([0,T]\times \YY)$  such that (up to a subsequence) we have 
\begin{align*}
\bar\iota_Nc^N\to \rho \quad & \text{strongly in }\rmL^\alpha([0,T]\ti\XX), 
\\
 \hat\iota_N J^N\rightharpoonup j \quad & \text{weakly in }\rmL^1([0,T]\times \YY), 
\\
  \liminf_{N\to\infty} \calD_{\alpha,N}(c^N,J^N)\geq \calD_\alpha(\rho,j) \quad 
    &\text{and}\quad \liminf_{N\to\infty} \calE_N(c^N(t))\geq \calE(\rho(t))
    \text{ for all } t\in[0,T].
\end{align*}
    \item For $(\rho,j)\in\CE$ with 
    $\esssup_{t\in[0,T]}\cE(\rho(t))<\infty$ and $\cD_{\alpha}(\rho,j) <\infty$,
there exists a recovery sequence $(c^N,J^N)_N\subset\overline{\CE}_N$ such that
\begin{align*}
    \bar\iota_Nc^N\to \rho \quad & \text{strongly in }\rmL^\alpha([0,T]\times \XX),
    \\
  \hat\iota_N J^N\rightharpoonup j \quad & \text{weakly in } \rmL^1([0,T]\times \YY), 
  \\
    \limsup_{N\to\infty}\calD_{\alpha,N}(c^N,J^N) \leq \calD_\alpha(\rho,j)
    \quad &\text{and} \quad
    \limsup_{N\to\infty}\calE_N(c^N(t)) \leq \calE(\rho(t)) \text{ for all } t\in[0,T].  
\end{align*}

\end{enumerate}
\end{theorem}

\begin{remark}
    For ease of presentation the above theorem is formulated for the homogeneous stationary  
    distribution $c^*(x)\equiv 1$ for \eqref{eq:PME-Intro} and $c^*_k=1$ for \eqref{eq:DiscretePME}. 
    Thus, the above result means \emph{simple EDP convergence} in the sense of 
    \cite[Def.\,2.7]{MiMoPe21EFED}.  
    As we will see in Section~\ref{sec:ExtensionDrift} our arguments extend to drift potentials $V$
    of class $\mathrm{W}^{1,\infty}$, which induce the non-homogeneous stationary distribution 
    $c^*= \frac1Z \mathrm{e}^{-V}$. Since we also have simple EDP-converge in these cases, the result 
    of this paper even provides the stronger convergence called \emph{EDP convergence with tilting},  
    cf.\ \cite[Def.\,2.14]{MiMoPe21EFED}. 
\end{remark}

To conclude that the limit $(\rho,j)$ solves the limit gradient flow equation, we rely in addition on the chain-rule identities for the discrete and continuum
systems Theorems~\ref{thm:CRContinuous} and~\ref{thm:CRDiscrete}, respectively, and we assume the well-preparedness of the initial data. By the uniqueness of the solution of \eqref{eq:PME-Intro}, the convergence holds for the full sequence.

\begin{corollary}[Convergence of solutions]\label{cor:conv_sol}
    Consider $\rho_0\in\mathrm{dom}(\calE)$ and let $(c_0^N)_{N\in\bbN}$ with $\sup_{N\in\bbN}\calE_N(c^N_0)<\infty$ be well-prepared, i.e., satisfying\ $\bar\iota_Nc^N_0\to \rho_0$ in $\rmL^1(\XX)$ and $\calE_N(c^N_0)\to \calE(\rho_0)$ as $N\to\infty$.
    For each $N\in\bbN$ let $c^N\in\rmL^1([0,T];\calP(\XN))$ be the solution of \eqref{eq:DiscretePME} on $\bbZ^d_N$ in the sense of Theorem~\ref{thm:CRDiscrete} with initial datum $c_0^N$. 
    
    Then, we have $\bar\iota_N c^N\to\rho$ strongly in $\rmL^1([0,T]\times \XX)$, where $\rho$ is the solution of the gradient flow equation \eqref{eq:PME-Intro} on $\bbT^d$ in the sense of Corollary \ref{cor:ContSolutions} with initial datum $\rho_0$. 
\end{corollary}

The proofs of the $\Gamma$-convergence result is given in Section \ref{sec:ProofConvergence}, where we show the necessary compactness, the liminf-estimate, and construct the recovery sequence. 

In Section \ref{sec:chain-rule} we show that the chain rules and energy-dissipation principles for the continuous system hold. \bigskip

\section{Proof of the chain rule for the continuum system}\label{sec:chain-rule}

For the chain rule in Theorem \ref{thm:CRContinuous}, we first translate results from \cite{gess2025porous}. We define the functional $\calA_\alpha:\rmL^1\big([0,T];\calM(\XX)\big) \to [0,\infty] $ via  
\begin{align*}
\calA_{\alpha}(\rho) 
&\coloneqq
\inf_{\theta}\left\{ \int_{0}^{T}\frac 1 2 \left\|\theta\right\|_{\rmL^2([0,T]\times \YY)}^2:(\rho,\rho^{\alpha/2}\theta)\in\CE\right\}
= \inf_{j}\left\{ \int_{0}^{T}\cR_{\alpha}(\rho,j)\dd t:(\rho,j)\in\CE\right\}.
\end{align*}
Moreover, we define the so-called \textit{skeleton equation} given
by
\[
\partial_{t}\rho=\div\left(\frac{1}{\alpha}\nabla\rho^{\alpha}-\rho^{\alpha/2}g\right),\quad g\in\rmL^2([0,T]\times \YY).
\]
We observe that $(\rho,g)$ satisfies the skeleton equation if and only if $(\rho,-\tfrac{1}{\alpha}\nabla\rho^{\alpha}+\rho^{\alpha/2}g)\in\CE$.

The minimal $\L^2$-energy of $g$ defines the \textit{dynamic
cost}
\begin{align}
\cJ_{\alpha}(\rho) &\coloneqq \frac{1}{2}\inf_{g}\left\{ \|g\|_{\rmL^2([0,T]\times \YY)}^2:(\rho,-\frac{1}{\alpha}\nabla\rho^{\alpha}+\rho^{\alpha/2}g)\in\CE\right\}\label{eq:DynamicCost}\\
&=\frac{1}{2}\inf_{j}\left\{ \left\|\frac{j}{\rho^{\alpha/2}}+\frac{1}{\alpha}\frac{\nabla\rho^{\alpha}}{\rho^{\alpha/2}}\right\|_{\rmL^2([0,T]\times \YY)}^2:(\rho,j)\in\CE\right\}\notag \\
 &= \frac{1}{2}\inf_{j}\left\{ \left\|\frac{j}{\rho^{\alpha/2}}+\frac{2}{\alpha}\nabla\rho^{\alpha/2}\right\|_{\rmL^2([0,T]\times \YY)}^2:(\rho,j)\in\CE\right\}\notag,
\end{align}
where we have used that $\frac{1}{\alpha}\frac{\nabla\rho^{\alpha}}{\rho^{\alpha/2}}=\frac{2}{\alpha}\nabla\rho^{\alpha/2}$.

Now we can cite the crucial results from \cite{gess2025porous}. 

\begin{theorem}[{\cite[Lem.\,.5, Lem.\,3.7, Thm.\,4]{gess2025porous}\footnote{Note that there is a sign error in \cite[Eq. (11.8)]{gess2025porous}}}]
\label{thm:GHResult} 
Let $\rho\in AC([0,T],\rmL^1(\bbT^d))$ satisfy the initial bound $\cE(\rho(0))<\infty$. 
Then, the following statements hold true:
\begin{enumerate}[(i)]
\item
\label{thm-item:GHResult_1}
The optimization problems characterizing $\cA_{\alpha}$ and $\cJ_{\alpha}$ have unique minimizers $\theta_\ast$ and $g_\ast$, which are characterized by the membership
\begin{align*}
    \theta_\ast, g_\ast \in \Lambda_{\rho}\coloneqq\overline{\left\{ \rho^{\alpha/2}\nabla\phi:\phi\in C^{1,2}([0,T]\ti\bbT^{d})\right\} }^{\rmL^2([0,T]\ti\YY))}.
\end{align*}

\item 
\label{thm-item:GHResult_2}
The minimzers $\theta_\ast$ of $\cA_{\alpha}$ and $g_\ast$ of $\cJ_{\alpha}$ satisfy pointwise a.e.\ in $[0,T]\ti\bbT^d$ the identity
\begin{align*}
    g_\ast=\theta_\ast+\frac{2}{\alpha}\Pi_{\rho}\nabla\rho^{\alpha/2},
\end{align*}
where we denoted by $\Pi_{\rho}:\rmL^2([0,T]\ti\YY)\to\Lambda_{\rho}\subset\rmL^2([0,T]\ti \YY)$ the orthogonal $\L^2$-projection onto the space $\Lambda_{\rho}$.
\item 
\label{thm-item:GHResult_3}
It holds the chain-rule-type identity
\[
\cJ_{\alpha}(\rho)=\cE(\rho(T))-\cE(\rho(0))+\int_{0}^{T}\cS_{\alpha}(\rho(t))\dd t+\cA_{\alpha}(\rho),
\]
allowing both sides to be infinite. 
In particular, if $\cJ_{\alpha}(\rho)<\infty$, then we have $\rho^{\alpha/2}\in\L^2([0,T];\rmH^{1}(\bbT^{d}))$
and $\nabla\rho^{\alpha/2}\in\Lambda_{\rho}$ a.e.\ in
$[0,T]$.

\end{enumerate}
\end{theorem}

Using the nontrivial results 
\eqref{thm-item:GHResult_1}, \eqref{thm-item:GHResult_2}, and \eqref{thm-item:GHResult_3} 
from Theorem \ref{thm:GHResult}, we are now ready to complete the proof of the chain rule as stated in 
Theorem \ref{thm:CRContinuous}, see the following Theorem \ref{thm:chain_rule}. 
Later we will use the stronger approximation results from 
Theorem \ref{thm-item:GHResult_4}for the construction of a recovery sequence as it provides 
convergence of the functionals for regularized curves.

\begin{theorem}\label{thm:chain_rule}
Let $(\rho,j)\in\CE$ satisfy $\esssup_{t\in[0,T]}\cE(\rho(t))<\infty$ and $\cD_{\alpha}(\rho,j) <\infty$.
Then, it holds
\[
    \cE(\rho(T))+\cD_{\alpha}(\rho,j)=\cE(\rho(0))+\frac{1}{2}\left\|\frac{2}{\alpha}\nabla\rho^{\alpha/2}+\frac{j}{\rho^{\alpha/2}}\right\|_{\rmL^2([0,T]\times \YY)}^2.
\]
In particular, Theorem~\ref{thm:CRContinuous} holds true.
\end{theorem}
\begin{proof}
Given $(\rho,j)\in\CE$, we observe that by the bound on the dissipation, we have that both $\nabla\rho^{\alpha/2}$ 
and $j/\rho^{\alpha/2}\eqqcolon\theta$ are bounded in $\rmL^2([0,T]\times \YY)$. 
This implies that both sides of the claimed identity are well defined and bounded.

By definition the $\rmL^2$-orthogonal projection $\Pi_{\rho}:\rmL^2([0,T]\times \YY)\to\Lambda_{\rho}\subset\rmL^2([0,T]\times \YY)$ satisfies for all $\bar{\theta}\in\Lambda_{\rho}$ the identity
$\langle\theta,\bar{\theta}\rangle_{\rmL^2([0,T]\times \YY)}=\langle\Pi_{\rho}\theta,\bar{\theta}\rangle_{\rmL^2([0,T]\times \YY)}$.

Now observe that by Theorem~\ref{thm:GHResult}\eqref{thm-item:GHResult_1},\eqref{thm-item:GHResult_2} there exists a unique $\theta_\ast \in\Lambda_\rho$ s.t. $\cA_{\alpha}(\rho)=\frac{1}{2}\|\theta_\ast\|_{\rmL^2([0,T]\times \YY)}^2$
and $\cJ_{\alpha}(\rho)=\frac{1}{2}\|\theta_\ast+\frac{2}{\alpha}\Pi_{\rho}\nabla\rho^{\alpha/2}\|_{\rmL^2([0,T]\times \YY)}^2=\frac{1}{2}\|\theta_\ast+\frac{2}{\alpha}\nabla\rho^{\alpha/2}\|_{\rmL^2([0,T]\times \YY)}^2$,
where for the last identity we used that $\nabla\rho^{\alpha/2}\in\Lambda_{\rho}$.
Furthermore, $(\rho,\rho^{\alpha/2}\theta_\ast)\in\CE$ and hence $\Pi_\rho\theta =\theta_\ast$.
With this, Theorem~\ref{thm:GHResult}\eqref{thm-item:GHResult_3} and the Hilbert space identity $\langle x,y\rangle = \frac{1}{2}\|x+y\|^2-\frac{1}{2}\|x\|^2-\frac{1}{2}\|y\|^2$ yield
\begin{equation}
\label{eq:CR-extension}
\begin{aligned}
    \cE(\rho(0))&-\cE(\rho(T))  
    = \int_{0}^{T}\cS_{\alpha}(\rho(t))\dd t+\cA_{\alpha}(\rho)-\cJ_{\alpha}(\rho)\\
    &\qquad =\frac{1}{2}\Big\|\frac{2}{\alpha}\nabla\rho^{\alpha/2}\Big\|_{\rmL^2([0,T]\times \YY)}^2
    +\frac{1}{2}\|\theta_\ast\|_{\rmL^2([0,T]\times \YY)}^2
    -\frac{1}{2}\Big\|\theta_\ast+\frac{2}{\alpha}\nabla\rho^{\alpha/2}\Big\|_{\rmL^2([0,T]\times \YY)}^2\\
    &\qquad=-\Big\langle\frac{2}{\alpha}\nabla\rho^{\alpha/2},\theta_\ast\Big\rangle_{\rmL^2([0,T]\times \YY)}
     =-\Big\langle\frac{2}{\alpha}\nabla\rho^{\alpha/2},\theta\Big\rangle_{\rmL^2([0,T]\times \YY)}\\
    &\qquad =\frac{1}{2}\Big\|\frac{2}{\alpha}\nabla\rho^{\alpha/2}\Big\|_{\rmL^2([0,T]\times \YY)}^2
    +\frac{1}{2}\|\theta\|_{\rmL^2([0,T]\times \YY)}^2
    -\frac{1}{2}\Big\|\theta+\frac{2}{\alpha}\nabla\rho^{\alpha/2}\Big\|_{\rmL^2([0,T]\times \YY)}^2\\
    &\qquad =\int_{0}^{T}\cS_{\alpha}(\rho(t))\dd t
    + \int_{0}^{T}\cR_{\alpha}(\rho,j)\dd t
    -\frac{1}{2}\Big\|\frac{j}{\rho^{\alpha/2}} + \frac{2}{\alpha}\nabla\rho^{\alpha/2}\Big\|_{\rmL^2([0,T]\times \YY)}^2\\
    &\qquad =\cD_{\alpha}(\rho,j)-\frac{1}{2}\Big\|\frac{j}{\rho^{\alpha/2}} + \frac{2}{\alpha}\nabla\rho^{\alpha/2}\Big\|_{\rmL^2([0,T]\times \YY)}^2,
\end{aligned}
\end{equation}
The third identity in the above chain in particular implies \eqref{eq:chain-rule_continuum}, 
which means that Theorem~\ref{thm:CRContinuous} is established. This concludes the proof.
\end{proof}

\section{Proof of convergence}
\label{sec:ProofConvergence}

The aim of this section is to prove Theorem~\ref{thm:Convergence}, the EDP-convergence of the discrete gradient systems to the continuum gradient system. 
We split the section in three parts, first focusing on the compactness in Section~\ref{ssec:EstimComp}, then establishing the lower limit in Section \ref{ssec:LowLimDiss}, and finally constructing the recovery sequence in \ref{ssec:Recovery}.

To show compactness, we rely on 
the $N$-uniform $\rmL^\infty$-bound for the energies and the $N$-uniform bound of the dissipation functionals to obtain suitable a priori estimates for the embedded discrete concentrations $\rho^N= \bar\iota_N c^N$.

The lower limit inequalities are then obtained for each rate and each slope term, independently, relying on Ioffe's liminf theorem and a dualization argument.

The construction of the recovery sequence is obtained by regularization argument using the results from \cite{fehrman2023non} and a reconstruction of the discrete concentrations and fluxes in the spirit of a finite volume discretization.

Throughout this section, we fix a time horizon $T>0$.

\subsection{Compactness}
\label{ssec:EstimComp}

We start our considerations from the $N$-uniform $\rmL^\infty$-bound on the energies and the $N$-uniform bound on the dissipations:
\begin{subequations}
    \label{eq:AprioriEstimBasic}
\begin{align}
C^E	& \coloneqq \sup_{N\in\bbN}\sup_{t\in[0,T]} \calE_N(c^N(t)) < \infty,
	\label{eq:AprioriEstimBEnergy}\\
C^D	&\coloneqq\sup_{N\in\bbN}\calD_{\alpha,N}(c^N,J^N) < \infty.
	\label{eq:AprioriEstimBDiss}
\end{align}
\end{subequations}
In particular, these imply bounds on the rate term $\int_0^T \calR_{\alpha,N}(c^N,J^N)\leq C^D$ and the slope term $\int_0^T\calS_{\alpha,N}(c^N)\leq C^D$. Analyzing the slope term \eqref{eq:DiscreteSlope}, we introduce the vector $U^N\in\L^1(\bbZ^d_N)$ given by $U_k^N\coloneqq(c_k^N) ^{\alpha/2}$. Therfore, we have
\begin{align}\label{eq:DiscreteSlopeInU}
\calS_{\alpha,N}(c^N) = \frac 1 2\Big\|\frac{2}{\alpha} N \babla U^N\Big\|_{\L^2(\bbZ^d\times\Eu)}^2
\quad \text{and hence}\quad 
\frac 1 2\Big\|\frac{2}{\alpha} N \babla U^N\Big\|_{\L^2([0,T],\L^2(\bbZ^d\times\Eu))}^2\leq C^D.    
\end{align}

Using the embeddings from Section \ref{ssec:Gamma-limit}, we define the curves 
\[
\rho^N\coloneqq\bar\iota_Nc^N, \qquad j^N\coloneqq\hat\iota_N J^N.
\]

As a first step, we establish a discrete Poincar\'e inequality, which will allow us to 
control the $\rmL^\alpha$-norm of $\rho$. 
\begin{lemma}[Modified discrete Poincaré inequality]\label{lem:DiscPoinIn}
    Let $f\in \rmL^1(\XN)$ be nonnegative. Then for all $\gamma>0$ there exists a constant $C>0$ (depending only on $d$) such that
    \[
    \|f\|_{\rmL^2(\XN)}\leq CN\|\babla f\|_{\rmL^2(\YN)} + 2^{1/\gamma} \|f^{\gamma}\|_{\rmL^1(\XN)}^{1/\gamma}.
    \]
\end{lemma}
In space-continuous domains, the inequality follows from a Gagliardo-Nirenberg inequality, see e.g. Rem. 5 in \cite{Nirenberg} which allows all $\gamma>0$. One way to prove it is by using a Poincaré inequality to bound the difference of the function and its mean by the gradient. For $\gamma\geq 1$, $\|f^{\gamma}\|_{\rmL^1(\XN)}^{1/\gamma}=\|f\|_{\rmL^\gamma(\XN)}$, and the inequality follows by Jensen's inequality since the mean of $f$ can be controlled by the $\L^\gamma$ norm. For $\gamma\in(0,1)$, the mean is estimated by a pointwise-bound and Markov's inequality. In the discrete setting, we redo the proof using the latter method, which works for all $\gamma>0$.
\begin{proof}
    Let $Z\coloneqq\{k\in\bbZ^d_N:f_k^\gamma\leq 2 \|f^\gamma\|_{\rmL^1(\XN)}\}$. By Markov's inequality, the counting measure of $Z$ satisfies $|Z|\geq \frac 1 2 N^d$. Hence, we can estimate the mean  $\overline f \coloneqq \|f\|_{\rmL^1(\XN)}$ of the non-negative vector $f$ by
    \begin{align*}
    \overline f &\leq \frac{1}{|Z|} \sum_{k\in Z} f_k  + \frac{1}{|Z|} \sum_{k\in Z} |f_k-\overline f|
    \\ 
     &\leq
    2^{1/\gamma} \|f^{\gamma}\|_{\rmL^1(\XN)}^{1/\gamma} + \frac{2}{N^d}\sum_{k\in \bbZ^d_N} |f_k-\overline f|
    \leq 2^{1/\gamma} \|f^{\gamma}\|_{\rmL^1(\XN)}^{1/\gamma} + 2 \|f-\overline f\|_{\rmL^2(\XN)},
    \end{align*}
    where we have used that $\frac{1}{|Z|}\leq \frac{2}{N^d}$ and the Cauchy-Schwarz/Hölder inequality for sums.

    The vector $f{-}\overline f$ has average zero, which allows to apply a discrete Poincaré inequality 
    (see e.g.\ \cite[Prop.\,24]{matthes2025structure}), i.e., there is a constant $C_d$  
    (independent of $N$) such that $\|f-\overline f\|_{\rmL^2(\XN)}\leq C_d N\|\babla f\|_{\rmL^2(\YN)}$. Hence, we conclude that
    \[
    \|f\|_{\rmL^2(\XN)} \leq \|f-\overline f\|_{\rmL^2(\XN)} + \overline f \leq C_d N\|\babla f\|_{\rmL^2(\YN)} + 2^{1/\gamma}\|f^{\gamma}\|_{\rmL^1(\XN)}^{1/\gamma} + 2 C_d N\|\babla f\|_{\rmL^2(\YN)},
    \]
    which shows the claimed estimate for $C=3C_d$.
\end{proof}

\begin{corollary}
    For $c\in\calP(\XN)$, we have
    \begin{align*}
        \|c^\alpha\|_{\rmL^1(\XN)}\le C^2\alpha^2 \calS_{\alpha,N}(c) + 2^{\alpha+1}.
    \end{align*}
\end{corollary}
\begin{proof}
    We apply Lemma \ref{lem:DiscPoinIn} for $f=U\coloneqq c^{\alpha/2}$ and $\gamma=2/\alpha$, to obtain the estimate $\|c^\alpha\|_{\rmL^1(\XN)}^{1/2}=\|U\|_{\rmL^2(\XN)}\leq C\|N \babla U\|_{\rmL^2(\YN)} + 2^{\alpha/2}\|c\|_{\rmL^1(\XN)}^{2/\alpha}$. Hence, we obtain the claimed estimate by squaring both sides and using $c\in\calP(\XN)$ as well as \eqref{eq:DiscreteSlopeInU}.
\end{proof}

With the above estimate, we are now in a position to show uniform BV control in space of the sequence $((\rho^N)^\alpha)_N$ by adapting an argument from~\cite[Lemma~4.7]{HT23}.
This control serves as one step towards an Aubin-Lions-Simon-type argument, while also implying an improvement of integrability, which later will allow us to deduce better time regularity.

\begin{lemma}[Spatial regularity and integrability]\label{lem:spatial_reg_NEW}
    Let $c^N$ satisfy the a priori estimates \eqref{eq:AprioriEstimBasic}, and let $\|c^N\|_{\L^1(\bbZ^d_N)}=1$. 
    Then, the sequence $((\rho^N)^\alpha)_N$ is bounded in $\rmL^1([0,T];\rmB\rmV(\bbT^d))$.
    In particular, the sequence $(\rho^N)_N$ is bounded in $\rmL^\alpha([0,T];\rmL^{\frac{\alpha d}{d-1}}(\bbT^d))$ and in $\rmL^{\alpha + \frac{1}{d}}([0,T]\times\XX))$.
\end{lemma}
\begin{proof}
	We begin our considerations with the following observation: For $x,y\in\bbT^d$ define the set of cell boundaries intersecting the line between $x-y$ and $x$
    \begin{align*}
        \mathrm{Int}(x,y) \coloneqq \set{(k,e)\in\YN: [x-y,x]\cap\partial Q^N_{k+e}\cap\partial Q^N_k \ne \emptyset}.
    \end{align*}
    On the other hand, for $y\in\bbT^d$, $k\in\bbZ^d_N$, and $e\in\Eu$ define the set of points $x$ such that the line between $x-y$ and $x$ intersects the boundaries between $Q^N_k$ and $Q^N_{k+e}$ 
    \begin{align*}
        \mathrm{Int}(y,k,e) \coloneqq \set{x\in\bbT^d: [x-y,x]\cap\partial Q^N_{k+e}\cap\partial Q^N_k \ne \emptyset}. 
    \end{align*} 
    Then, denoting $U^N = (c^N)^{\alpha/2}$, 
    it holds for all $x,y\in\bbT^d$ 
    \begin{equation*}
    \begin{aligned}
        \abs[\big]{\bra[\big]{\rho^N(x-y)}^\alpha-\bra[\big]{\rho^N(x)}^\alpha} 
        &=  
        \sum_{k\in\bbZ^d_N}\sum_{e\in\Eu}\abs{(U^N_{k+e})^2-(U^N_k)^2}\one_{\mathrm{Int}(x,y)}(k,e)\\
        &= 
        \sum_{k\in\bbZ^d_N}\sum_{e\in\Eu}\abs{(U^N_{k+e})^2-(U^N_k)^2}\one_{\mathrm{Int}(y,k,e)}(x).
    \end{aligned}
    \end{equation*}
    Noticing that $\mathrm{Int}(y,k,e)$ is an (oblique) cylinder with base $\partial Q^N_{k+e}\cap\partial Q^N_k$ (which has area $1/N^{d-1}$) and axis parallel to $y$, integrating this inequality w.r.t. $x$, and summing over all pairs of cells and species, we obtain for any $y\in\bbT^d$
	 \begin{align*}
        \int_0^T\int_{\bbT^d}&\abs[\big]{\bra[\big]{\rho^N(x-y)}^\alpha-\bra[\big]{\rho^N(x)}^\alpha}\dd x\dd t
        \le \frac{\abs{y}}{N^{d-1}} \int_0^T\sum_{k\in\bbZ^d_N}\sum_{e\in\Eu}\abs{(U^N_{k+e})^2-(U^N_k)^2}\dd t\\
        &= \frac{\abs{y}}{N^d}  \int_0^T\sum_{k\in\bbZ^d_N}\sum_{e\in\Eu} \bra[\Big]{U^N_{k+e}+U^N_k} N\abs[\Big]{U^N_{k+e}-U^N_k}\dd t
        \\
        &\leq |y| \int_0^T \bigg(\|U^N\|_{\L^2(\bbZ^d_N)}^2 + \|N\babla U^N\|_{\L^2_N(\bbZ^d_N)}^2 \bigg)\dd t
        \\
        &\le |y|\int_0^T \bigg((2 C^2+1) \|N\babla U^N\|_{\L^2_N(\bbZ^d_N)}^2 + 2^{\alpha+1}\|c^N\|_{\L^1(\bbZ^d_N)}^\alpha\bigg)\dd t\\
        &\le |y|\big(\alpha^2\big(C^2+\tfrac{1}{2}\big)C^D + 2^{\alpha+1}T\big)\eqqcolon\tilde C |y|,
    \end{align*}    
    where we have used that \eqref{eq:DiscreteSlopeInU} and Lemma \ref{lem:DiscPoinIn}.
    In particular, for every $\varphi\in \rmC^1([0,T]\times\bbT^d)$ and every $l = 1,\ldots, d$ we can approximate $\partial_{x_l}\varphi$ by difference quotients to obtain
    \begin{align*}
        \int_0^T\int_{\bbT^d}\bra[\big]{\rho^N}^\alpha \partial_{x_l}\varphi \dd x\dd t 
        \le  \tilde C\norm{\varphi}_{L^\infty},
    \end{align*}
    i.e., $(\rho^N)^\alpha$ is uniformly bounded in $\rmL^1([0,T];\rmB\rmV(\bbT^d))$ and hence also in $\rmL^1([0,T];\rmL^{\frac{d}{d-1}}(\bbT^d))$, which shows the first two claims. 

    The third bound is obtained by interpolating between the spaces $\rmL^\alpha([0,T];\rmL^{\frac{\alpha d}{d-1}}(\XX))$ and $\rmL^\infty([0,T];\rmL^1(\XX))$.
\end{proof}

A crucial step in our analysis are the a priori estimates for the scaled flux $\frac1N J^N$ in terms 
of the superlinear function $\C$. 
The argument relies on the following inequality established in~\cite[Eqn.\,(2.7)]{FHKM22GEAE} 
(see also \cite[App.\,A]{HMS25} for a proof),
\begin{equation}\label{eq:magical_estimate}
\forall\, q>1,\ s\in \R,\ \sigma\geq 0:\qquad    
    \C(s) \leq \frac q{q{-}1}\!\; \CC(s|\sigma) + \frac4{q{-}1} \!\; \sigma^q\, ,
\end{equation}
and the uniform a priori bound of $(\rho^N)_N$ in $\rmL^{\alpha +\frac1d}([0,T]\ti \XX)$ 
obtained in Lemma \ref{lem:spatial_reg_NEW}. 

\begin{proposition}[Compactness of fluxes]
\label{prop:FluxBound} 
Let $(c^N,J^N)$ satisfy the a priori estimates \eqref{eq:AprioriEstimBasic}. 
Then, there exists $C_{\mathrm{flux}}>0$
such that for all $N\in\bbN$ we have
\begin{align*}
\frac{1}{N^d}\sum_{k\in\bbZ^d_N}\sum_{e\in\Eu}\int_0^T \C\bra[\bigg]{\frac{J^N_{k,e}}{N}} \dd t \leq C_{\mathrm{flux}}.
\end{align*}
Moreover, there exists a curve of fluxes $j$ satisfying $\sum_{e\in\Eu}\int_0^T\int_\XX \C(j_e) \dd x \dd t \leq C_{\mathrm{flux}}$
such that along a (not renamed) subsequence, we have $j^N \rightharpoonup j$ weakly in $\rmL^1([0,T]\times\XX)$, where we recall $j^N=\bar\iota_N J^N$ defined in \eqref{eq:def.iotaFlux.diff.1D}.
\end{proposition}
\begin{proof} 
    Defining $\sigma^N_{k,e} = (c_kc_{k+e})^{\alpha/2}$, Lemma~\ref{lem:spatial_reg_NEW} gives a uniform bound in $\rmL^q([0,T]\ti\XN)$ with $q=1+\frac1{\alpha d} >1$. Thus, using the estimate~\eqref{eq:magical_estimate}, the result follows exactly as in the proof of \cite[Prop.\,5.5]{HMS25}.
\end{proof}

We are now in the position to show strong compactness for $\rho^N$.

\begin{proposition}[Strong compactness of $(\rho^N)_{N\in\N}$]\label{prop:strong_compactness}
Let $(c^N,J^N)\in\lCE_N$ satisfy \eqref{eq:AprioriEstimBasic}.
Then, there exists $\rho\in \rmL^{\alpha+\frac1d} ([0,T]\ti \XX)$ such that (along a subsequence) $\rho^N = \bar\iota_N c^N \to \rho$ strongly in $\rmL^\alpha([0,T]\ti \XX)$.
\end{proposition}
\begin{proof}
    We will argue similar to the proof of \cite[Proposition 3.12]{mielke2025derivation}, i.e., our aim is to apply the Aubin-Lions-type result \cite[Theorem 2]{rossi2003tightness} and then upgrade the topology via \cite[Proposition 1.10]{rossi2003tightness}.
    
    To establish temporal equicontinuity, we recall the definition of $j^N$ in \eqref{eq:def.iotaFlux.diff.1D}, which yields
    \begin{align*}
        \langle J^N,\babla\bar\iota^*_N \varphi \rangle_N 
        &= \langle j^N,\nabla\varphi \rangle
        \le \norm{\nabla\varphi}_{\rmL^\infty(\XX)}\norm[\big]{j^N}_{\rmL^1\YYY}.
    \end{align*}
    Next, we consider any partition $(t_m)_{m=1}^M$, $M\in\bbN$ of $[0,T]$. 
    Then, the previous bound, the discrete continuity equation, and 
    Proposition~\ref{prop:FluxBound} yield, for every $\varphi\in \rmC^1(\XX)$,
    the estimate 
    \begin{align*}
         \sum_{m=1}^M \langle \rho^N(t_m)
           {-}\rho^N(t_{m-1}), \varphi\rangle
        &= \sum_{m=1}^M \langle c^N(t_m){-}c^N(t_{m-1}),
              \bar\iota^*_N\varphi\rangle_N
        = \sum_{m=1}^M\int_{t_{m-1}}^{t_m} \langle J^N,\nabla\bar\iota^*_N \varphi \rangle \dd t\\
        &\le C\norm{\nabla\varphi}_{\rmL^\infty(\XX)}.
    \end{align*}
    Taking suprema with respect to $\varphi\in\set{\varphi\in \rmC^1(\XX)$: 
    $\norm{\varphi}_{\mathrm{W}^{1,\infty}(\XX)}\le 1}$ and the partition, we obtain 
    $\sup_N\norm{\rho^N}_{\mathrm{BV}([0,T];(\mathrm{W}^{1,\infty}(\XX))^\ast)}
    <\infty$. 
    In particular, it holds
    \begin{align}\label{eq:t-equicontinuity}
        \lim_{h\downarrow 0}\sup_{N\in\bbN}\int_0^{T-h} \norm{\rho^N(t{+}h) - \rho^N(t)}_{(\mathrm{W}^{1,\infty}(\XX))^\ast} \to 0.
    \end{align}

    Regarding the spatial regularity, Lemma~\ref{lem:spatial_reg_NEW} and the energy control 
    \eqref{eq:AprioriEstimBEnergy} imply that $\rho^N$ is bounded in $\rmL^1([0,T];Z)$ for 
    $Z\coloneqq \{r\in \rmL\log\rmL(\XX): r^\alpha\in \mathrm{BV}(\XX)\}$, where we denoted 
    $\norm{r}_{\rmL\log\rmL(\XX)} = \int_X \abs{r}\log(1{+}\abs{r})\dd x$.
    Furthermore, we have the compact embedding $Z \Subset \rmL^1(\XX)$.
    Indeed, consider a sequence $(r_n)_n$ bounded in $Z$.
    By Helly's selection theorem there exists $s\in\rmL^1(\XX)$ s.t. (along a subsequence) $r_n^\alpha \to s$ pointwise a.e.\ in $X$ and hence (along the same subsequence) $r_n \to r \coloneqq s^{1/\alpha}$ a.e.\ in $X$.
    Using the Vitali convergence theorem, the uniform $\rmL\log\rmL$-bound on $(r_n)_n$ upgrades this pointwise convergence to the claimed strong convergence in $\rmL^1(\XX)$.
    
    The compact embedding $Z \Subset \rmL^1(\XX)$ implies that $\calF(r) \coloneqq \norm{r^\alpha}_{\mathrm{BV}(\XX)} + \norm{r}_{\rmL\log\rmL(\XX)}$ is a normal coercive integrand in the sense of \cite[Eq: (1.7a,b,c)]{rossi2003tightness}.
    With \eqref{eq:t-equicontinuity} this allows us to apply \cite[Theorem 2]{rossi2003tightness} to obtain relative compactness of $(\rho^N)_N$ in $\calM([0,T];\rmL^1(\XX))$.
    Finally, again by the uniform energy bound $(\rho^N)_N$ is uniformly integrable in $\rmL^1([0,T]\times \XX)$, which concludes the proof by applying \cite[Proposition 1.10]{rossi2003tightness}.
\end{proof}

To later obtain a lower limit inequality for the dissipation functionals, we must ensure that the limit objects from Proposition~\ref{prop:FluxBound} and Proposition~\ref{prop:strong_compactness} satisfy the continuity equation. 
To this end, recall from Lemma \ref{lem:CE.DiscCont} that if $(c^N,J^N)\in\lCE_N$, then $(\rho^N,j^N) = (\bar\iota_N c^N, \hat\iota_N J^N)\in\CE$.
The following lemma shows that this membership indeed passes through the limit.
\begin{proposition}[Pointwise-in-time convergence and closedness of $\CE$]\label{prop:CE_closed}
    Let $(\rho,j)$ be a limit of $(\rho^N,j^N)_{N\in\bbN}\subset\CE$ in the sense of Propositions~\ref{prop:strong_compactness} and \ref{prop:FluxBound}. 
    Then, $\rho\in \AC([0,T];\calP(\XX))$ and (along a subsequence) $\rho^N(t)\rightharpoonup^\ast\rho(t)$ weakly-$^\ast$ in $\calP(\XX)$ for all $t\in[0,T]$.
    
    In particular, it holds $(\rho,j)\in\CE$. 
\end{proposition}
\begin{proof}
    The weak-$^\ast$ convergence $\rho^N(t)\rightharpoonup^\ast\rho(t)$ for all $t\in[0,T]$ and absolute continuity in time of the limit curve follow from the bounds in Proposition~\ref{prop:FluxBound} by arguing analogously to \cite[Lemma 4.5]{HT23}.
    This concludes the proof, since by definition the set $\CE$ is closed with respect to this convergence and the weak-$\rmL^1$ convergence of the fluxes shown in Proposition~\ref{prop:FluxBound}.
\end{proof}

To prove the lower limit inequality for the slopes, we will employ a convergence result for the differences of the piecewise constantly embedded concentrations. 
To simplify notation, we introduce for all $N\in\bbN$ and $y\in\R^d$ the 
\emph{translation operator} $\shift^N_y$ defined by
\begin{align}\label{eq:shift}
    \shift^N_y:\rmL^1(\bbT^d)\to \rmL^1(\bbT^d),\quad \shift^N_y\phi(x)\coloneqq\phi\Big(\Big(x+\frac y N\Big)\!\!\!\!\!\mod 1\Big),
\end{align}
where the modulus is applied componentwise.
With this, recalling $U^N_k= (c_k^N)^{\alpha/2}$ and $u^N = \bar\iota_N U^N = (\rho^N)^{\alpha/2}$, we introduce 
\begin{align}\label{eq:def_nabla_N}
    \nabla_N u^N \coloneqq N \sum_{e\in\Eu}\bra{\shift^N_eu^N-u^N}e.
\end{align}
This allows to rewrite the discrete slope $\calS_{\alpha,N}(c^N)$ in \eqref{eq:DiscreteSlope} in a third way by using \eqref{eq:DiscreteSlopeInU}:
\begin{align}\label{eq:DiscreteSlope3}
    \calS_{\alpha,N}(c^N) = \frac{1}{2} \Big\|\frac \alpha 2 N \babla U^N\Big\|^2_{\L^2(\bbZ^d_N\times\Eu)} =  \frac{1}{2} \Big\|\frac \alpha 2 \sum_{e\in\Eu}N(\shift_e^N u^N -u^N)e\Big\|^2_{\L^2(\bbT^d)} = \frac 1 2 \Big\|\frac \alpha 2 \nabla_N u^N\Big\|^2_{\L^2(\bbT^d)}.
\end{align}
Hence, the a priori estimates \eqref{eq:AprioriEstimBasic} together with the strong convergence from Proposition \ref{prop:strong_compactness} provide immediately the following proposition.
\begin{proposition}[Convergence of differences]\label{prop:convergence_of_derivatives}
    Let $(c^N,J^N)$ satisfy the a priori estimates \eqref{eq:AprioriEstimBasic}.      
    Let $\rho$ be the limit of $(\bar\iota_N c^N)_N$ from Proposition \ref{prop:strong_compactness}. 
    Denote $u\coloneqq \rho^{\alpha/2}$.
    For $N\in\bbN$ let $u^N$ and $\nabla_N u^N$ be as above.
    
    Then, it holds $u\in \rmL^2([0,T]; \rmH^1(\bbT^d))$,
    $u^N\to u$ strongly in $\rmL^2([0,T]\ti  \XX)$ 
    and along a (not renamed) subsequence $\nabla_N u^N\rightharpoonup \nabla u$ weakly in $\rmL^2([0,T]\ti  \XX)$.
\end{proposition}
\begin{proof}
    The strong convergence $\rho^N\to\rho$ in $\L^\alpha(\bbT^d)$ directly implies $u^N\to u$ in $\L^2(\bbT^d)$.
    For the differences $\nabla_N u^N = N \sum_{e\in\Eu}\bra{\shift^N_eu^N-u^N}e$,
    we use that $\bar\iota_N$ commutes with pointwise multiplication to obtain $\norm{\nabla_N u^N}_{\rmL^2([0,T]\ti \YY)}^2 \le \alpha^2 K^S/2$ and hence (along a subsequence) $\nabla_N u^N \rightharpoonup v$ weakly in $\rmL^2([0,T]\ti \YY)$ for some $v \in \rmL^2([0,T]\ti \YY)$. 
    This $v$ is the weak gradient of $u$. Indeed, let $\varphi\in \rmC^\infty([0,T]\ti \XX)$. Then, for every $e\in \Eu$ (and the above subsequence) we have
	\begin{align*}
		&\int_0^T\int_\XX v(t,x)\cdot e\; \varphi(t,x)\dd x \dd t 
		= \lim_{N\to\infty} \int_0^T\int_\XX\bra*{\frac{u^N(t,x+e/N)-u^N(t,x)}{1/N}}\varphi(t,x)\dd x \dd t\\
        =&\; \lim_{N\to\infty}\int_0^T\int_\XX u^N(t,x)\bra*{\frac{\varphi(t,x-e/N)-\varphi(t,x)}{1/N}}\dd x \dd t
        =-\int_0^T\int_\XX u(t,x)\partial_{x_e}\varphi(t,x)\dd x \dd t.
    \end{align*}
    In particular, $u\in \rmL^2([0,T];\rmH^1(\bbT^d))$ and the proof 
    is concluded.
\end{proof}

\subsection{Liminf estimates}
\label{ssec:LowLimDiss}

In the previous section we have obtained candidate curves that may be solution for \eqref{eq:PME-Intro} in the sense of Corollary \ref{cor:ContSolutions}. We will now prove lower limit inequalities for the rate and slope terms independently involving that limit.
\begin{proposition}\label{prop:LiminfSlope}
    Let $(c^N,J^N)$ satisfy the a priori estimates \eqref{eq:AprioriEstimBasic}. 
    Let $u = \rho^{\alpha/2}$ be the $\rmL^2$-limit of $u^N = \bar\iota_N(c^N)^{\alpha/2}$ from Proposition~\ref{prop:convergence_of_derivatives}.
    Then, it holds
    \begin{align*}
        \liminf_{N\to\infty}\int_0^T\calS_\alpha^N(c^N)\dd t \ge \int_0^T\calS_\alpha(\rho)\dd t
    \end{align*}
\end{proposition}

\begin{proof}
    By Proposition~\ref{prop:convergence_of_derivatives} we have along a (not renamed) subsequence $\nabla_N u^N\rightharpoonup \nabla u$ weakly in $\rmL^2([0,T]\ti \YY)$. 
    Expressing the slope term by \eqref{eq:DiscreteSlope3} the lower semicontinuity of the norm yields the claimed lower limit
    \begin{align*}
        \liminf_{N\to\infty}\int_0^T\!\calS_\alpha^N(c^N)\dd t 
        = \liminf_{N\to\infty} \frac{2}{\alpha^2} \Big\| \nabla_N u^N\Big\|^2_{\L^2([0,T]\ti \bbT^d;\bbR^d)}
        \ge \frac{2}{\alpha^2}\Big\| \nabla u\Big\|^2_{\L^2([0,T]\ti \bbT^d;\bbR^d)}
        = \int_0^T\!\calS_\alpha(\rho)\dd t.
    \end{align*}
\end{proof}

Next, we focus on the rate part $\calA_\alpha$ of the the dissipation functional $\cD_{\alpha}$.  
In particular, we must to recover the quadratic dissipation from the cosh-type dissipation. 
This is done by dualization argument relying on the equivalence (see \cite[Thm.\,3.7]{Atto84VCFO})
or the recent usage in \cite[Thm.\,6.2\,(i)]{HT23}):
\[
\Psi= \underset{N\to \infty}{\Gamma_\text{\!w}\text{-}\!\liminf} \, \Psi_N 
 \quad \Longleftrightarrow \quad 
 \Psi^* = \underset{N\to \infty}{\Gamma_\text{\!s}\text{-}\!\limsup} \, \Psi^*_N, 
\]
where $\Gamma_\text{\!w}$ and $\Gamma_\text{\!s}$ indicates the weak and the strong topology. 
Before exploiting this in Proposition \ref{prop:LiminfRate}, we present the result linking
the cosh-type dual potentials $\cR^*_{\alpha,N}$ to the quadratic dual dissipation 
potentials $\cR^*_\alpha$ via the simple expansion $ N^2 \C^*(\frac rN) \to \frac12 r^2$ as 
$N\to \infty$.
To this end, we recall the embedding operator $\hat \iota_N$ from \eqref{eq:def.jotaFlux} and consider its adjoint, the coarse graining map $\hat\iota_N^\ast: \rmC(\YY) \to \YN$. 
A direct computation shows that it is given by
\[
(\hat\iota_N^\ast\xi)_{k,e} = \frac 1 N  N^{d}\int_{Q^N_0}(1-\lambda^N_e)\shift^N_{k+e}\xi_e + \lambda^N_e\shift^N_k\xi_e\dd x,
\]
where $\lambda^N_e \coloneqq N x\cdot e$ is in $[0,1]$ on $Q^N_0$ and where we recall the translation operator $\shift^N_k$ introduced in~\eqref{eq:shift}.
Indeed, setting $\lambda^N_{k,e} = \shift^N_{-k}\lambda^N_e$, for $\xi\in \rmC(\YY)$ and $J \in \calM(\YN)$ we obtain
\begin{equation*}
\begin{aligned}
    \skp{\hat\iota_N J,\xi} &= \frac{1}{N} \sum_{k,e}\int_{Q^N_k} \pra{J_{k-e,e} (1-\lambda^N_{k,e}) + J_{k,e} \lambda^N_{k,e}}\xi_e\dd x\\
    &= \frac{1}{N} \sum_{k,e} J_{k,e} \int_{Q^N_{k+e}} (1-\lambda^N_{k+e,e})\xi_e\dd x 
    +  \int_{Q^N_k}\lambda^N_{k,e}\xi_e\dd x\\
    &= \frac{1}{N^d}\sum_{k,e}J_{k,e} \frac 1 N  N^{d}\int_{Q^N_0}(1-\lambda^N_e)\shift^N_{k+e}\xi_e + \lambda^N_e\shift^N_k\xi_e\dd x
    = \skp{J,\hat\iota_N^\ast\xi}_N.
\end{aligned}
\end{equation*}
The scaling factor $1/N$ can be viewed as a geometric factor arising from the difference in dimension of the cells and their boundaries.
Hence, it arises dually to the scaling factor between $j$ and $J$.
Furthermore, note that being $\xi$ continuous on $\bbT^d$ and hence uniformly continuous, it holds for all $k \in\bbZ^d_N$, $e\in\Eu$ that
\begin{align}\label{eq:hat-iota_bar-iota_relation}
    \hat{\iota}_{N}^{*}\xi_{k,e} = \frac 1 N  N^{d}\int_{Q^N_0} \shift^N_k\xi_e + (1-\lambda^N_e)(\shift^N_{k+e} - \shift^N_k)\xi_e\dd x = \frac{1}{N}(\bar{\iota}_{N}^{*}\xi_e)_{k}+o(1/N).
\end{align}
With these considerations, we are now in a position to link the dual dissipation potentials. 
\begin{lemma}\label{lem:R-ast_limsup}
Let $c^{N}$ such that $\bar{\iota}_{N}c^{N}\to\rho$ in $\L^{\alpha}(\mathbb{T}^{d})$.
Then, for any vector field $\xi\in C(\bbT^{d},\R^{d})$ it holds
\[
\limsup_{N\to\infty}{\cal R}_{\alpha,N}^{*}(c^{N},\hat\iota_N^*\xi)\le {\cal R}_{\alpha}^{*}(\rho,\xi).
\]
\end{lemma}
\begin{proof}

We recall that $\C^*(r)=\C^*(-r)=\C^*(|r|)$ and that $[0,\infty)\ni r\mapsto \C^*(r)$ is increasing, and, 
as before, we denote $\sigma^N_{k,e} = \bra{c^N_kc^N_{k+e}}^{\alpha/2}$. 
Then, by~\eqref{eq:hat-iota_bar-iota_relation} it holds 
\begin{align*}
    \calR_{\alpha,N}^\ast (c^N,\hat\iota^*_N\xi) 
    &= \frac{1}{N^d} \sum_{k\in\bbZ^d_N} \sum_{e\in \Eu} N^2 \sigma^N_{k,e} \C^*\bra[\big]{\tfrac1N(\bar\iota^*_N\xi_e)_k + o\bra[\big]{\tfrac1N}}.
\end{align*}
Next, note that by the definition of $\C^\ast$ it holds for all $r\in[0,\infty)$ and all $N\in\bbN$ 
\begin{align}\label{eq:C*-cosh-bound}
    N^2\C^*\bra[\Big]{\frac{r}{N}}\leq \frac{r^2}{2}\cosh\bra[\Big]{\frac{r}{N}}.
\end{align}
Our aim is to apply this with $r=(\bar\iota^*_N\xi_e)_k + o(1)$, which is why we introduce the scalar
\[
    a_N\coloneqq\max_{k\in\bbZ^d_N, e\in\mathrm{E}^d}\big\{\cosh\big(\tfrac1N(\bar\iota^*_N\xi_e)_k + o\bra[\big]{\tfrac1N}\big)\big\}\in[1,\infty),
\]
and observe that being $\xi$ bounded, $a_N\to 1$ as $N\to\infty$.
Since $\bar\iota_N\sigma^N_e = (\rho^N\, \shift^N_e\rho^N)^{\alpha/2} \to \rho^\alpha$ in $\rmL^1(\XX)$, this allows us to derive from \eqref{eq:C*-cosh-bound} that
\begin{align*}
    \calR_{\alpha,N}^\ast (c^N,\hat\iota^*_N\xi) &\leq \frac{a_N}{2} \frac{1}{N^d} \sum_{k\in\bbZ^d_N} \sum_{e\in \Eu} \sigma^N_{k,e} \abs{(\bar\iota^*_N\xi_e)_k + o(1)}^2\\
    &= \frac{a_N}{2}\frac{1}{N^d} \sum_{k\in\bbZ^d_N} \sum_{e\in \Eu}  \sigma^N_{k,e}\bar\iota^*_N(|\xi_e|^2)_k + o(1)
    = \frac{a_N}{2} \sum_{e\in \Eu}  \big\langle \sigma^N,\bar\iota^*_N\big(\abs{\xi_e}^2\big)\big\rangle_N + o(1)\\
    &= \frac{a_N}{2} \sum_{e\in \Eu} \big\langle \bar\iota_N\sigma^N_e,\big(\abs{\xi_e}^2\big)\big\rangle + o(1)
    \overset{N\to \infty}{\longrightarrow} \frac12 \int_\XX \rho^\alpha\abs{\xi}^2\dd x
    = \calR_\alpha^\ast(\rho,\xi).
\end{align*}
This concludes the proof.
\end{proof}

Having linked the cosh-type and quadratic dual dissipation potentials, we now
obtain the lower limit for the rates using convex duality.

\begin{proposition}\label{prop:LiminfRate}
    Let $(c^N,J^N)$ satisfy the a priori estimates \eqref{eq:AprioriEstimBasic}. Moreover, let $\rho$ be the limit from $\bar\iota_Nc^N$ from Proposition~\ref{prop:strong_compactness}, and let $j$ be the limit of $\hat\iota_N J^N$ from Proposition~\ref{prop:FluxBound}. 
    Then, we have
    \[
    \liminf_{N\to\infty} \int_0^T \calR_{\alpha,N}(c^N,J^N)\dd t\geq\int_0^T \calR_\alpha(\rho,j) \dd t.
    \]
\end{proposition}
\begin{proof}
    We 
    employ Lemma \ref{lem:R-ast_limsup}. 
    By the duality of $\C$ and $\C^\ast$, we have any $\xi^N:\YN\to \bbR$
    \begin{align*}
        \langle J^N,&\xi^N\rangle_N 
        = \frac{1}{N^d} \sum_{k\in\bbZ^d_N} \sum_{e\in \Eu} \xi^N_{k,e} J^N_{k,e}\\
        &\le \frac{1}{N^d} \sum_{k\in\bbZ^d_N} \sum_{e\in \Eu} \pra[\big]{N^2 \bra[\big]{c^N_kc^N_{k+e}}^{\alpha/2} \C^\ast(\xi^N_{k,e}) + \C\bra{J^N_{k,e}|N^2 \bra[\big]{c^N_kc^N_{k+e}}^{\alpha/2}}}\\
        &= \calR_{\alpha,N}^\ast (c^N,\xi^N) + \calR_{\alpha,N} (c^N,J^N).
    \end{align*} 
    Given $\xi \in \rmC([0,T]\ti  \XX,\R^d)$ we set $\xi^N=\hat{\iota}_{N}^{*}\xi$ and obtain $\xi^N \to \xi$ in $\rmL^\infty(\bbT)$.
    Then, using the weak-$\rmL^1$ convergence $\hat\iota_N J^N \rightharpoonup j$, we find 
\[
\int_0^T\langle J^{N},\xi^{N}\rangle_N\dd t
= \int_0^T\langle J^{N},\hat{\iota}_{N}^{*}\xi\rangle_N\dd t
= \int_0^T \langle\hat{\iota}_{N}J^{N},\xi\rangle \dd t
\to \int_0^T\langle j,\xi\rangle\dd t.
\]
Lemma \ref{lem:R-ast_limsup} with Fatou's lemma to pull the \emph{limsup} out of the time integral, and convex duality, hence yield
\begin{equation}\label{eq:DualityEstimate}
    \begin{aligned}
        \int_0^T  &\langle j, \xi\rangle - \calR_\alpha^\ast(\rho,\xi) \dd t 
        \leq \lim_{N\to\infty} \int_0^T \langle J^N,\xi^N\rangle_N \dd t - \limsup_{N\to\infty} \int_0^T \calR_{\alpha,N}^\ast (c^N,\xi^N) \dd t\\
        &= \liminf_{N\to\infty}\bra[\bigg]{\int_0^T \langle J^N,\xi^N\rangle_N - \calR_{\alpha,N}^\ast (c^N,\xi^N) \dd t} 
        \leq \liminf_{N\to\infty} \int_0^T \calR_N (c^N,J^N) \dd t  =:C_*.
    \end{aligned} 
\end{equation}
By the a priori estimate  \eqref{eq:AprioriEstimBDiss} we have $C_*<\infty$; hence  
the negative of the left-hand side of~\eqref{eq:DualityEstimate}, which equals 
\[
Q_{\rho,j}(\xi)\coloneqq \int_0^T \!\int_\bbT \frac{1}{2} \rho^{\alpha}|\xi|^2- 
j\cdot \xi \dd x \dd t 
\]
is bounded  from below by $-C_*$ for all $\xi\in \rmC([0,T]\ti  \XX,\R^d)$. 
We can now approximate arbitrary $\xi \in \rmL^\infty([0,T]\ti \YY)$ by $\xi_k 
\in \rmC([0,T]\ti\YY)$ such that $\|\xi_k\|_\infty \leq \|\xi\|_\infty$ and 
$\xi_k(t,x)\to \xi(t,x)$ a.e. Thus, the lower bound $Q_{\rho,j}(\xi)\geq -C_*$ extends
all $\xi \in \rmL^\infty([0,T]\ti \YY)$. Hence, choosing $\xi_* = \frac{\delta}{|j|} j$ 
wherever $\big(\rho=0$ and $|j|>0\big)$ and $\xi_*=0$ otherwise we obtain 
\[
-C_* \leq Q_{\rho,j} (\xi_*) = \int_0^T\!\int_\bbT 0- \delta |j| \bm1_{\{\rho=0\}} 
\dd x \dd t  = - \delta \| j\bm1_{\{\rho=0\}} \|_{\rmL^1([0,T]\ti\bbT)}. 
\]
Choosing $\delta $ suitably, this implies that $j=0$ a.e.\ on $\set{\rho=0}$. 
With this, we can define $(\rho^{-\alpha/2}j)(t,x)$ to equal $0$ whenever $\rho(t,x)=0$ and 
\[
Q_{\rho,j}(\xi)=\int_0^T \!\int_\bbT \frac{1}{2} \big| \rho^{\alpha/2}\xi\big|^2- 
(\rho^{-\alpha/2} j)\cdot (\rho^{\alpha/2}\xi) \dd x \dd t . 
\]
Now taking the supremum of $ -Q_{\rho,j}(\xi)$ we easily find 
\[
\calR_\alpha (\rho,j)=\int_0^T\!\int_\bbT \frac{|j|^2}{2\rho^\alpha} \dd x \dd t 
= \sup_{\xi \in \rmL^\infty([0,T]\ti\YY)} -Q_{\rho,j}(\xi) \leq C_*,
\]
which is the desired result.  In particular, this implies that 
$\rho^{-\alpha/2}j\in \rmL^2([0,T]\ti \YY)$. 
\end{proof}

\subsection{Recovery sequence}\label{ssec:Recovery}

The construction of the recovery sequence relies on the following crucial smooth approximation result \cite[Thm.\,39]{fehrman2023non} (see also \cite[Prop.\,3.3]{gess2025porous}).

\begin{theorem}[{\cite[Thm.\,39 and its proof]{fehrman2023non}}]
\label{thm-item:GHResult_4}
Let $S \subset C([0,T],\L^1(\bbT^d))$ be the set of all strictly positive and bounded $\rho$ such that there exists $\rho_0\in C^\infty(\bbT^d)$ strictly positive and $g\in \rmC^{1,2}([0,T]\ti \bbT^d)$ satisfying $(\rho,-\frac 1 \alpha \nabla \rho^\alpha  + \rho^{\alpha/2}g)\in\CE$ and the initial condition $\rho(0,\cdot )=\rho_0$.
Then, $\calJ_\alpha$ as defined in \eqref{eq:DynamicCost} is equal to the lower semi-continuous envelope in the space $\L^1([0,T]\ti\bbT^d)$ of its restriction to $S$, in short $\calJ_\alpha = \overline{\calJ_\alpha|_S}$.

Moreover, let $\rho \in\mathrm{dom}(\calJ_\alpha)$ and let $g_\ast$ be its minimizer.\footnote{The minimizer exists by Theorem~\ref{thm:GHResult}.} 
Then, there exists a sequence $(\rho_n,g_n)_{n\in\bbN} \subset S\times \rmC^{1,2}([0,T]\ti \bbT^d)$ with $(\rho_n,-\frac 1 \alpha \nabla \rho^\alpha + \rho^{\alpha/2}g_n)\in\CE$, $\rho_n\in[\frac 1{2n},n]$, and $\rho_n\in \rmC^{2,3}([0,T]\ti  \bbT^d)$ for all $n\in\N$, and such that we have the convergences
\[
\rho_n\to\rho \text{ in }\L^1([0,T]\ti \bbT^d),\quad g_n\to g_\ast \text{ in }\L^2([0,T]\ti \bbT^d),\text{ and }\calJ_\alpha(\rho_n)\to\calJ_\alpha(\rho).
\]
\end{theorem}

We slightly rephrase the above Theorem~\ref{thm-item:GHResult_4} and combine it with the chain rule Theorem~\ref{thm:chain_rule} to deduce that the rate and slope terms are also smoothly approximated.

\begin{proposition}\label{prop:smooth-approx}
    Let $(\rho,j_\ast)\in\CE$ with $\rho_0\in\mathrm{dom}(\calE)$ and $j_\ast$ being the minimizer of the map $j\mapsto\int_{0}^{T}\cR_{\alpha}(\rho,j)\dd t$.
    Then, there is a sequence $(\rho_n,j_n)_{n\in\bbN}\subset\CE$ with $\rho_n\in \rmC^{2,3}([0,T]\ti  \XX)$ such that $\frac 1{2n}\le \rho_n\le 2n$, and $j_n\in C^{1,2}([0,T]\ti \YY)$ for all $n\in\bbN$, which satisfies as $n\to\infty$
    \begin{align}\label{eq:smooth-approx_strong-convergence}
        \rho_n\to\rho \text{ in }\L^{\alpha+\frac{2}{d}}([0,T]\ti\bbT^d),
        \qquad&\qquad 
        j_n\to j_\ast \text{ in }\L^1([0,T]\ti\YY),
    \end{align}
    the energy limit $\calE(\rho_n(t))\to\calE(\rho(t))$ for all $t\in[0,T]$,
    and the rate and slope limits
    \begin{align}
        \label{eq:ApproximationDissipation}
        \int_0^T\calR_\alpha(\rho_n,j_n) \dd t \to \int_0^T\calR_\alpha(\rho,j_\ast) \dd t,
        \qquad&\qquad
        \int_0^T\calS_\alpha(\rho_n) \dd t \to \int_0^T\calS_\alpha(\rho) \dd t.
\end{align}
\end{proposition}
\begin{proof}
    First, recall that $\rho_0\in\mathrm{dom}(\calE)$ implies $\rho\in\mathrm{dom}(\calJ_\alpha)$.
    Indeed, this follows from the chain rule Theorem~\ref{thm:GHResult}\eqref{thm-item:GHResult_3} and the inequality $\calJ_\alpha(\rho) \le \calA_\alpha(\rho) + \int_0^T\calS_\alpha(\rho)\dd t$, which holds due to Theorem~\ref{thm:GHResult}\eqref{thm-item:GHResult_2} and the definitions.
    
    With this, denote by $g_\ast$ the minimizer of $\calJ_\alpha(\rho)$. 
    Then, Theorem~\ref{thm-item:GHResult_4} in particular implies that there exists a sequence 
    $(\rho_n,g_n)_{n\in\bbN}$ such that $(\rho_n,-\frac 1 \alpha \nabla \rho_n^\alpha 
    + \rho_n^{\alpha/2}  g_n)\in\CE$ with $\rho_n$ as in the statement of this proposition, and 
    $g_n\in C^{1,2}([0,T]\ti \YY)$ for each $n\in\bbN$, which satisfy the limits $g_n\to g_\ast$ in 
    $\L^2([0,T]\ti\YY)$ and $\rho_n\to\rho$ 
    in $\rmL^1([0,T]\ti\XX)$. 

    Here, the convergence of the initial energies $\calE(\rho_n(0))\to\calE(\rho(0))$ follows from the 
    explicit construction of the regularized initial data in the proof of 
    \cite[Thm.\,39]{fehrman2023non}, which is by truncation and mollification.

    To construct the approximation for the rate and slope terms, we introduce $\theta_n \coloneqq g_n 
    - \tfrac{2}{\alpha}\nabla\rho_n^{\alpha/2}$, which by the lower bound and regularity of $\rho_n$ and 
    the regularity of $g_n$ is also $\rmC^{1,2}([0,T]\ti \YY)$.
    
    Furthermore, by the chain rule Theorem~\ref{thm:chain_rule}\eqref{thm-item:GHResult_3}, the 
    convergence of the initial energy, the lower semicontinuity of the final energy, and the strong $\rmL^2$-convergence $g_n\to g_*$, it 
    holds
    \begin{align*}
        \limsup_{n\to \infty}\bra[\Big]{\frac{1}{2}\norm{\theta_n}_{\rmL^2_{t,x}}^2 + \frac{1}{2}\norm[\Big]{\frac{2}{\alpha}\nabla\rho_n^{\alpha/2}}_{\rmL^2_{t,x}}^2}
        &= 
        \limsup_{n\to \infty}\bra[\Big]{\calE(\rho_n(0)) - \calE(\rho_n(T)) + \frac{1}{2}\norm{g_n}_{\rmL^2_{t,x}}^2}\\
        \le \calE(\rho(0)) - \calE(\rho(T)) + \frac{1}{2}\norm{g_\ast}_{\rmL^2_{t,x}}^2 
        &= \frac{1}{2}\norm{\theta_\ast}_{\rmL^2_{t,x}}^2 
        + \frac{1}{2}\norm[\Big]{\frac{2}{\alpha}\nabla\rho^{\alpha/2}}_{\rmL^2_{t,x}}^2.
    \end{align*}
    Together with the individual weak-$\rmL^2$ convergences $\theta_n\rightharpoonup\theta_\ast$ and $\nabla\rho_n^{\alpha/2}\rightharpoonup\nabla\rho^{\alpha/2}$ (up to a subsequence), the lower semicontinuity of the $\rmL^2$-norm, and the parallelogram identity, this yields $\theta_n \to \theta_\ast$ and $\nabla\rho_n^{\alpha/2} \to \nabla\rho^{\alpha/2}$ both strongly in $\rmL^2([0,T]\ti\YY)$.
    
    With this, denoting $j_n \coloneqq \rho_n^{\alpha/2}\,\theta_n$ and recalling $j_\ast = \rho^{\alpha/2}\,\theta_\ast$, it follows the strong  limit $j_n\to j_\ast$ in $\rmL^1([0,T]\ti\YY)$ and \eqref{eq:ApproximationDissipation}.
    In particular, once more passing to the limit in the chain rule identity, the convergence of all the other terms now implies $\calE(\rho_n(T)) \to \calE(\rho(T))$.
    But since the chain rule identity also holds on shorter time intervals, we obtain the convergence $\calE(\rho_n(t)) \to \calE(\rho(t))$ for all $t\in[0,T]$.

    Finally, the improved strong limit $\rho_n\to\rho$ in $\rmL^{\alpha+\frac{2}{d}}([0,T]\ti\XX)$ follows by applying the torus version of Gagliardo-Nirenberg inequality to obtain for $p = \tfrac{2d}{d-2}$ ($p <\infty$ for $d=1,2$) the convergence
    \begin{align*}
        \|\rho_n^{\alpha/2} - \rho^{\alpha/2}\|_{\rmL^2_t\rmL^p_x} \le C\bra[\big]{\|\nabla (\rho_n^{\alpha/2} - \rho^{\alpha/2})\|_{\rmL^2_{t,x}}+\|\rho_n-\rho\|_{\rmL^1_{t,x}}^{\alpha/2}} \overset{n\to\infty}{\longrightarrow}0.
    \end{align*}
    From this, one concludes by interpolating between the above norm and the $\rmL^\infty_t\rmL^1_x$-norm.
\end{proof}

With this approximation result, we are now in the position to construct recovery sequences.

\begin{proposition}
Let $(\rho,j)\in\CE$ with $j\in\rmL^1([0,T]\ti  \YY)$ satisfy $\calD_\alpha(\rho,j)<\infty$ and 
$\esssup_{t\in[0,T]}\calE(\rho(t))<\infty$. 
Then, there exists a sequence $(c^N,J^N)\in\overline{\CE}_N$ such that we have $\bar\iota_Nc^N\to \rho$ strongly in $\rmL^{\alpha+\frac{2}{d}}([0,T]\ti  \XX)$, $\hat\iota_N J^N\rightharpoonup j$ strongly in 
$\rmL^1([0,T]\ti  \YY)$ and we have
\[
    \limsup_{N\to\infty}\calD_N(c^N,J_N) \leq  \calD(\rho,j), 
    \quad\text{and}\quad  \limsup_{N\to\infty} \calE_N(c^N(t)) \leq  \calE(\rho(t))
    \text{ for all } t\in[0,T].
\]
\end{proposition}
\begin{proof}
The proof is done in several steps.
    \paragraph{Step 0: Regularization} Before constructing the discrete sequence $(c^N,J^N)$, we first observe that by  Proposition~\ref{prop:smooth-approx} we may assume that $(\rho,j)\in\CE$ satisfy $\rho\in \rmC^{2,3}([0,T]\ti \bbT^d)$ and  $j\in \rmC^{1,2}([0,T]\ti \YY)$. A diagonal argument then shows also convergence for the functionals.
    \paragraph{Step 1: Construction} 
    To derive a formula for the discrete quantities, we test the continuity equation by $\varphi(t,x) = \delta_{t_0}(t)\one_{Q_k^N}(x)$ for any $t_0\in[0,T], k\in\XN$ (which is possible due to the good regularity of $\rho$ and $j$).  
    Then, the divergence theorem yields a.e.\ on $[0,T]$ and for all $k\in\XN$
    \[
    \frac{\rmd}{\rmd t} \int_{Q_k^N} \rho\dd x =\int_{Q_k^N} \dot \rho\dd x 
     =-\int_{Q_k^N} \div j\dd x = -\int_{\partial Q_k^N} j \cdot \nu \dd s.
    \]
\noindent
\begin{minipage}[c]{0.60\textwidth}
     For all $e\in\Eu$ and $k\in\bbZ^d_N$, we define the interfaces of two neighboring cells $Q_{k-e}^N$ and $Q_k^N$ by $A^N_{k,e}\coloneqq Q_{k-e}^N\cap Q_{k}^N$. Moreover, we have 
    $\partial Q_k^N = \bigcup_{e\in \Eu} (A^N_{k,e}\cup A_{k+e,e}^N)$.
\end{minipage}
\hfill
\hspace{1.5cm}
\hfill
\begin{minipage}[c]{0.47\textwidth}   

    \begin{tikzpicture}[
    scale=0.8,
    >=stealth,
    every node/.style={font=\small}]

\fill[orange!12] (0,0) rectangle (2.5,2.5);
\fill[orange!12] (2.5,0) rectangle (5,2.5);

\draw[thick] (0,0) rectangle (2.5,2.5);
\draw[thick] (2.5,0) rectangle (5,2.5);

\draw[very thick, red!20!black] (2.5,0) -- (2.5,2.5);

\node[above=5pt, red!20!black] at (3.1,0.05) {$A^N_{k,e}$};

\node at (1.25,2.05) {$Q_{k-e}^N$};
\node at (3.75,2.05) {$Q_k^N$};

\draw[->, very thick, red!70!black]
    (2.5,1.25) -- (3.35,1.25)
    node[midway, above=3pt] {$e$};

\end{tikzpicture}

\end{minipage}
\noindent
Hence,
    \[
    \int_{\partial Q_k^N} j \cdot \nu \dd s = \sum_{e\in \Eu} \bigg( \int_{A_{k+e,e}^N} j\cdot e \dd s - \int_{A_{k,e}^N} j\cdot e \dd s\bigg).
    \]
    We define the concentration in $ Q^N_k$ and the flux which leaves $Q_k^N$ in direction $e\in\Eu$ by
    \[
    c^N_k\coloneqq N^d \int_{Q_k^N}\rho\dd x = \fint_{Q_k^N}\rho\dd x,\quad J^N_{k,e} \coloneqq N^d\int_{A_{k+e,e}^N}j\cdot e\dd s = N \fint_{A_{k+e,e}^N}j\cdot e\dd s.
    \]
    This provides for all $k\in\bbZ^d_n$ that $
    \dot c^N_k = N^d \int_{Q_k^N} \dot\rho\dd x = \sum_{e\in\Eu} \big(J^N_{k-e,e}-J^N_{k,e} \big) = -\bdiv J^N_k$,
    i.e., $(c^N,J^N)\in\lCE_N$. 
    \paragraph{Step 2: Convergence after embedding}   
    We embed the constructed discrete quantities, setting $\rho^N = \bar\iota_N c^N$ and 
    $j^N = \hat\iota_N J^N$ as in Definition~\ref{def:const_embedding}.
    The regularity of $\rho$ and $j$ and the choices of interpolation yield that $\rho^N\to \rho$ in 
    $\rmC([0,T]\ti \XX)$ and that $j^N \to j$ in $\rmC^1([0,T]\ti\YY)$, which is more than what 
    we obtained in Proposition~\ref{prop:smooth-approx}.
    Hence, in total we have the claimed strong convergences.
            
    \paragraph{Step 3: Functional limits}
    It remains to show that $\lim_{N\to\infty}\calE_N(c^N(t)) = \calE(\rho(t))$ for all $t\in[0,T]$ and that $\limsup_{N\to\infty}\calD_{\alpha,N}(c^N,J^N)  \leq \calD_{\alpha}(c,j)$.

    The former directly follows from the convergence $\rho^N\to \rho$ in $\rmC([0,T]\ti\XX)$.
    
    For the latter, we first consider the slope, recalling the notations $u^N = \bar\iota_N (c_k^N)^{\alpha/2}$ and $u = \rho^{\alpha/2}$. 
    Then, the strict positivity and regularity of $\rho$ implies that $\nabla_N u^N \to \nabla u$ strongly in $\rmL^2([0,T]\ti \YY)$, for the discrete gradient defined in \eqref{eq:def_nabla_N}.
    This equivalently yields
    \[
    \int_0^T\calS_{\alpha,N}(c^N)\dd t
    = \frac 1 2 \sum_{e\in\Eu} \Big\|\frac 2 \alpha \nabla_N u^N\Big\|_{\L^2([0,T]\ti \YY)}^2 
    \overset{N\to\infty}{\longrightarrow} \frac 1 2 \Big\|\frac 2 \alpha \nabla u\Big\|_{\L^2([0,T]\ti \YY)}^2 
    = \int_0^T\calS_\alpha(\rho)\dd t.
    \]
    
    Finally, for the rate term, we note that in particular $j^N\to j$ strongly in $\rmL^2([0,T]\ti\YY)$. With this, we use the elementary inequality $\frac 1 2r^2 \leq \C^*(r)$, which by convex duality implies $\CC\big( j\big| \sigma\big) \leq \frac{J^2}{2\sigma}$ to obtain
    \begin{align*}       
    \int_0^T&\calR_{\alpha,N}(c^N,J^N) \dd t \leq \frac{1}{N^d}\sum_{k\in\bbZ^d_N}\sum_{e\in\Eu} 
       \int_0^T  \frac{|\frac1N J^N_{k,e}|^2}{2(c^N_kc^N_{k+e})^{\alpha/2}}  \dd t \\
    &\leq  \frac 1 2 \sum_{e\in\Eu} \int_0^T\int_{\bbT^d} \frac{|\frac1Nj_e^N|^2}{(\rho^N\, \shift^N_e\!\rho^N)^{\alpha/2}}\dd x \dd t + o(1) \overset{N\to\infty}{\longrightarrow} \int_0^T\int_{\bbT^d}\frac{|j|^2}{2 \rho^\alpha}\dd x \dd t 
    = \int_0^T \calR_\alpha(\rho,j) \dd t,
    \end{align*}
    where the term $o(1)$ is due to the piecewise constant interpolation and where we again used the positivity and strong convergence of $\rho$ from before.
    This concludes the proof.
\end{proof}

\section{Extension: Porous medium equation with drift}
\label{sec:ExtensionDrift}

We comment on the changes to our analysis when replacing the stationary distribution to a non-homogeneous 
measure, which is induced by a Lipschitz continuous potential $V\in\mathrm{W}^{1,\infty}(\bbT^d)$, which is the usual class of drift potentials for gradient flows.
This process is also known as \emph{tilting the energy} (cf.\ e.g.\ \cite{MiMoPe21EFED} and \cite{Peletier_Schlichting_2023}, which is entitled ``Cosh gradient systems and tilting'').
We begin by introducing on $\calP(\bbT^d)$ the tilted energy
\[
\calE^V(\rho) \coloneqq \int_{\bbT^d} \rho \log \rho + V \rho \dd x  =\int_\XX \LB\bigg(\frac{\rho}{\rho_V} \bigg) \rho_V \dd x ,
\]
and the analogue discrete version $\calE^V_N(c)\coloneqq\frac{1}{N^d} \sum_{k\in\bbZ^d_N}c_k \log c_k + V_k c_k$ with the ($N$-dependent) averages $V_k\coloneqq\fint_{Q_k^N}V(x)\dd x$. The stationary distribution is then (up to a normalization factor) given by $\rho=\e^{-V}$, or $c_k=\e^{-V_k}$. 
We leave the gradient operators and dissipation potentials unchanged (cf.\ Sections~\ref{ssec:GS_PME_cont} and \ref{ssec:GS_PME_disc}).

The continuum gradient system with the tilted energy induces the following PME with drift:
\begin{equation}\label{eq:cont-PME_tilted}
    \dot \rho = \div\big(\rho^\alpha \nabla \D \calE^V(\rho) \big) 
    = \div (\rho^{\alpha-1}\nabla \rho + \rho^\alpha \nabla V)).
\end{equation}

The discrete PME with drift reads
\begin{equation}\label{eq:disc-PME_tilted}
    \dot{c}_k = \frac{1}{\alpha} N^2 \sum_{e\in\Eu} \bigg\{\Big(\frac{c_{k+e}}{\e^{-V_{k+e}}}\Big)^{\alpha} -2\Big(\frac{c_{k}}{\e^{-V_{k}}}\Big)^{\alpha} + \Big(\frac{c_{k-e}}{\e^{-V_{k-e}}}\Big)^{\alpha}\bigg\}
\end{equation}
The change in energy also induces a change of the slopes, which then read
\begin{align*}  
    \calS_\alpha^V (\rho)&\coloneqq \frac 1 2 \int_{\bbT^d} \bigg| \frac 2 \alpha \nabla \bra[\Big]{\frac{\rho}{\e^{-V}}}^{\alpha/2} \bigg|^2\e^{-\alpha V} \dd x = \frac 1 2 \int_{\bbT^d} \bigg| \frac 2 \alpha \nabla\rho^{\alpha/2} +\rho^{\alpha/2}\nabla V \bigg|^2 \dd x,\\
    \calS_{\alpha,N}^V(c) &\coloneqq \frac{1}{N^d} \sum_{k\in\bbZ^d_N} \sum_{e\in \Eu} \frac{2}{\alpha^2} N^2  \abs[\bigg]{\Big(\frac{c_{k+e}}{\e^{-V_{k+e}}}\Big)^{\alpha/2}{-} \Big(\frac{c_{k}}{\e^{-V_{k}}}\Big)^{\alpha/2}}^2 \e^{-\frac{\alpha}{2}(V_k+V_{k+e})}.
\end{align*}

Moreover, we define the dissipation functionals $\calD_{\alpha,N}^V(c,J)\coloneqq\int_0^T \calS_{\alpha,N}^V(c) + \calR_{\alpha,N}(c,J) \dd t$ and $\calD_{\alpha}^V(\rho,j)\coloneqq\int_0^T \calS_{\alpha}^V(\rho) + \calR_{\alpha,N}(\rho,j) \dd t$, recalling that the primal dissipation potentials were not changed and are as in Sections~\ref{ssec:GS_PME_cont} and \ref{ssec:GS_PME_disc}, respectively.

We now restate and discuss the proof adaptations of the previous results in this paper in the tilted setting.
\begin{theorem}[EDP convergence for tilted systems]
Let $V\in \mathrm{W}^{1,\infty}(\bbT^d)$. Then, the same $\Gamma$-convergence result as Theorem \ref{thm:Convergence} holds true for the sequence of functionals $\calE^V_N$ and $\calD_{\alpha,N}^V$. Moreover, we have the analogous chain rule identities as Theorem \ref{thm:CRContinuous} and Theorem \ref{thm:CRDiscrete}.

In particular, PDE solutions to the tilted PME \eqref{eq:cont-PME_tilted} exist, they are equivalently characterized by satisfying the tilted energy-dissipation balance, and they are approximated by solutions to the discrete tilted PME \eqref{eq:disc-PME_tilted}.
\end{theorem}
\begin{proof}[Proof sketch] We briefly comment on the crucial steps to mimic the proof strategy of Section~\ref{sec:chain-rule} and Section~\ref{sec:ProofConvergence}.

\paragraph{Chain rules} The chain rule for the discrete setting including a drift potential is already 
part of \cite[Prop.\,6.1]{HMS25}. For the continuous setting, we use the decomposition $\calE^V(\rho) 
= \calE(\rho) + \int \rho V\dd x$. Since the chain rule holds for $t\mapsto \calE(\rho(t))$ and  
$ V \in \mathrm{W}^{1,\infty}$ is an admissible test function in the continuity equation, we get that 
$t\mapsto \int \rho(t) V\dd x$ is also absolutely continuous with $\L^1$-derivative 
$t\mapsto \int_\XX \nabla V \cdot j(t)\dd x$. 
Alternatively, one could also argue that $\rho^{\alpha/2}\nabla V \in\Lambda_\rho$ since 
$ V \in \mathrm{W}^{1,\infty}$, i.e., the orthogonality argument used for \eqref{eq:CR-extension} 
also extends to the tilted setting.

\paragraph{Compactness} By the assumption $V\in \mathrm{W}^{1,\infty}(\bbT^d)$, we first observe that 
the stationary measure $\omega = \e^{-V}$ is strictly positive and bounded. 
Moreover, the embedding of its discretization $\bar\iota^*_N\omega$ converges to $\omega$ strongly 
in $\rmL^\infty(\bbT^d)$ as $N\to\infty$. Introducing the relative densities $f\coloneqq\rho/\omega$ 
and their discrete analogues $f^N$, uniform boundedness for $\bar\iota_Nf^N$ in $\L^{\alpha+1/d}
([0,T]\ti\XX)$ as in Lemma \ref{lem:spatial_reg_NEW} can be easily derived.
This, in turn, implies the strong compactness analogously to Proposition \ref{prop:strong_compactness} 
by exploiting that $(f^N)^\alpha\in\mathrm{BV}(\bbT^d)$ and the strong convergence of $\omega^N$.
Finally, weak $\rmL^2$-convergence $\nabla_N (f^N)^{\alpha/2} \rightharpoonup \nabla f^{\alpha/2}$ 
follows as in the proof of Proposition~\ref{prop:convergence_of_derivatives}.

\paragraph{Liminf estimates} Once the compactness is derived, the liminf estimate for the tilted 
slopes follows directly from the representation $\calS^V_{\alpha,N}(c^N) = \frac{2}{\alpha^2} 
\| \nabla_N f^N\|^2_{\L^2(\bbT^d;\bbR^d)}$. The argument for the rate terms $\calR_{\alpha,N}$ 
is unchanged due to their independence of $V$.

\paragraph{Recovery sequence} As in Section~\ref{ssec:Recovery}, the construction of a recovery 
sequence relies again on regularization and finite volume approximation for smooth and positive 
densities. Regarding the former, we observe that the proof of Proposition~\ref{prop:smooth-approx} 
is easily adapted to the new setting, now obtaining in \eqref{eq:smooth-approx_strong-convergence} 
the limit $f_n\to f$ in $\L^{\alpha+\frac{2}{d}}([0,T]\ti \bbT^d)$, which is however equivalent 
of $\rho_n\to\rho$ in $\L^{\alpha+\frac{2}{d}}([0,T]\ti \bbT^d)$.
For the latter the only missing argument is the convergence of the slope terms $\calS_{\alpha,N}^V$. 
To obtain this, note that with the bound $V\in\mathrm{W}^{1,\infty}(\XX)$ standard arguments 
imply $\nabla_N V^N \to \nabla V$ in $\rmL^p(\XX)$ for all $p <\infty$, where $\nabla_N$ was defined 
in \eqref{eq:def_nabla_N}. On the other hand, we in particular have $(\rho^N)^{\alpha/2} \to 
\rho^{\alpha/2}$ in $\rmL^q([0,T]\ti \XX)$ for some $q>2$. This is enough for the product 
$ (\rho^N)^{\alpha/2} \nabla V$ to converge in $\rmL^2([0,T]\ti \XX)$, which is exactly 
the desired convergence of the new term in the slope $ \cS^V_{\alpha,N}$.
\end{proof}

\paragraph*{Acknowledgments.} A.M. is grateful for the hospitality and the inspiring atmosphere of the 
Vienna Centre for Advanced Studies (ViCAS). 
G.H. is funded by the Deutsche Forschungsgemeinschaft (DFG, German Research Foundation) under Germany’s Excellence Strategy – The Berlin Mathematics Research Center MATH+ (EXC-2046/2, project ID: 390685689).

\small{
\bibliographystyle{alpha_AMs}
\bibliography{bibliography}}

\end{document}